\documentclass[12pt]{amsart}
\usepackage[numbers,sort&compress]{natbib}

\usepackage{amsmath}
\usepackage{amssymb}
\usepackage{esint, enumitem}
\usepackage[hidelinks]{hyperref}

\newtheorem{theorem}{Theorem}[section]
\newtheorem{lemma}[theorem]{Lemma}

 \theoremstyle{definition}

\theoremstyle{remark}
\newtheorem{remark}[theorem]{Remark}
\allowdisplaybreaks[4]

\numberwithin{equation}{section}

\makeatletter
\@namedef{subjclassname@2020}{\textup{2020} Mathematics Subject Classification}
\makeatother

\usepackage[numbers,sort&compress]{natbib}
\begin{document}

\title[Hessian Estimates]
{Hessian estimates for the general Hessian quotient equation $\frac{\sigma_n}{\sigma_{n-1}}(\triangle uI-D^2u)=f(x,u,Du)$}

\author{Ni Xiang}
\address{Faculty of Mathematics and Statistics, Hubei Key Laboratory of Applied Mathematics, Hubei University,  Wuhan 430062, P.R. China}
\email{nixiang@hubu.edu.cn}

\author{Yuni Xiong$^\ast$}
\address{Faculty of Mathematics and Statistics, Hubei Key Laboratory of Applied Mathematics, Hubei University,  Wuhan 430062, P.R. China}
\email{202121104011767@stu.hubu.edu.cn}


\thanks{This research was supported by funds from the National Natural Science Foundation of China No.12571213}
\thanks{$\ast$ Corresponding author}

\begin{abstract}
In this paper, we establish interior Hessian estimates for admissible solutions of $\frac{\sigma_n}{\sigma_{n-1}}(\triangle uI-D^2u)=f(x,u,Du)$ for all dimensions $n\geq 2$, where $f$ is convex in $Du$ variable.  We first prove a new concavity inequality that yields the Jacobi inequality. Combining this inequality and the separation-propagation argument, we derive a doubling inequality and complete the proof by applying a generalization of Savin's small perturbation theorem. Finally, we exhibit a family of uniformly convex solutions demonstrating that the estimate will fail without the convexity assumption on the right-hand side.
%To overcome the lack of uniform ellipticity,
\end{abstract}

\maketitle
%%%%%%%%%%%%%%%%%%%%%%%%%%%%%%%%%%%
\section{Introduction}
In this paper, we investigate Hessian estimates to the general Hessian quotient equation
\begin{align}\label{eq120401}
\frac{\sigma_n}{\sigma_{n-1}}(U)=f(x,u,Du),\quad U=\triangle uI-D^2u,
\end{align}
where $n\geq 2$ and $f\geq f_0>0$ is a smooth function. For a symmetric matrix $A$ with eigenvalues $\lambda=(\lambda_1,\cdots, \lambda_n)$, the $k$-th elementary symmetric function is defined by
\begin{equation*}
\sigma_k(A)= \sum _{1 \le i_1 < i_2 <\cdots<i_k\leq
n}\lambda_{i_1}\lambda_{i_2}\cdots\lambda_{i_k}, \quad 1\leq k\leq n.
\end{equation*}
The G{\aa}rding's cone is given by
$$\Gamma_k=\{\lambda\in\mathbb{R}^n|\sigma_m(\lambda)>0,\,m=1,\cdots,k\},$$
and we recall that $u \in C^2$ is called the admissible solution of \eqref{eq120401} if $\lambda(U)\in \Gamma_n$.

Research on interior estimates for Hessian equations has made great progress. Heinz \cite{H59} established the classical estimate for the two dimensional Monge-Amp\`{e}re equation, see also \cite{CHO16, Liu21}.
However, the existence of interior estimates is excluded by the famous counterexamples of Pogorelov \cite{P78} when $n \geq 3$. Urbas \cite{U90} later extended Pogorelov's construction to Hessian equations for $k \geq 3$.  Consequently, $\sigma_2$ equations have remained a primary focus of study.

For the quadratic equation $\sigma_2(D^2u)=1$, interior Hessian estimates were done by Warren-Yuan \cite{WY10} in the dimension three, see also \cite{Q24a,Q24b,Zhou24}. According to the doubling argument, the dimension four case was resolved by Shankar-Yuan $(f=1)$ \cite{SY25} and Fan $(f=f(x,u,Du))$ \cite{Fan25}. They also obtained estimates in higher dimensions $n\geq 5$ under dynamic semi-convexity. Earlier estimates in arbitrary dimensions were obtained for almost convex smooth solutions by McGonagle-Song-Yuan \cite{MSY19}, for semi-convex smooth solutions by Shankar-Yuan \cite{SY20}.
Recently, Li-Wu \cite{LW261} established Hessian estimates for admissible solutions in arbitrary dimensions by constructing a comparison function and propagating its separation from the solution. Subsequently, Qiu-Yan \cite{QY261} establish interior curvature estimates for admissible solutions of the constant graphical scalar curvature equation.

For Hessian quotient equations, the problem becomes more intricate due to their additional structural complexity. Ji-Liang \cite{JL26}, Jiao-Sui \cite{JS26} studied the operator $\frac{\sigma_2}{\sigma_1}(D^2u)$ and Lu \cite{Lu23} proved the interior estimate for convex solutions to $\frac{\sigma_3}{\sigma_1}(D^2u)$ in dimension three. Mei-Yan \cite{MY26} considered  $\frac{\sigma_3}{\sigma_l}(D^2u)=1$ for $l=1,2$ in arbitrary dimensions under the natural cone and semi-convex conditions. Lu \cite{Lu25} treated convex solutions to $\frac{\sigma_n}{\sigma_k}(D^2u)=f(x,u)$ in cases $k=n-1,n-2$ and constructed singular examples showing that such estimates generally fail when $k\leq n-3$. Recently, Fung \cite{Fung26} employed a doubling argument to obtain Hessian estimates for convex solutions of $\frac{\sigma_n}{\sigma_k}(D^2u)=f(x,u,Du),\, k=n-1, n-2$ under the condition that $\log f$ is convex in $Du$. For general cases
$$\frac{\sigma_k}{\sigma_l}(D^2u)=1,\quad 0\leq l<k\leq n,\quad k-l\in \{1,2\},$$
Lu-Tsai \cite{LT26} proved an interior Hessian estimate for convex solutions under an additional structural concavity assumption, which Tsai \cite{T26} subsequently verified for $k-l=1$.
Qiu-Yan \cite{QY262} and  Li-Wu \cite{LW262} obtained Hessian estimates for arbitrary dimensions under admissibility alone.
Lu-Yan \cite{LJ26} obtain the estimates of admissible solutions for the general right-hand side $f(x)$, where $f$ is positive and $\log$-Lipschitz continuous.

Furthermore, the Hessian operator $\sigma_k$ involving the matrix $\tau(\triangle u)I \pm D^2u$ is of significant interest in its own right.
When $k=n$, the corresponding equation is called the $(n-1)$ Monge-Amp\`ere equation which was introduced by Harvey-Lawson \cite{HL11, HL12}. The complex analogue has been studied extensively since it originates from the Gauduchon conjecture \cite{Ga84} which was solved by Szek\'{e}lyhid-Tosatti-Weinkove \cite{STW17}.
Moreover, this type of equation appears in prescribed curvature problems and plays an important role in conformal geometry. There is a vast literature on this subject, see \cite{CNS88,CJ21,Ger03,IV89,IV90,IV96,LT94,S86,S87} and references therein for a sample of results under varying assumptions. Consider the general Hessian quotient equation
\begin{equation*}
\frac{\sigma_{k}}{\sigma_{l}}(\tau\triangle u I-D^{2}u)=f, \quad \lambda(\tau\triangle u I-D^{2}u)\in \Gamma_k.
\end{equation*}
When $\tau=1$, Chen-Tu-Xiang \cite{CTX21} established the Pogorelov estimate for $l+2\leq k\leq n$ with $f(x,u,Du)$. Chen-Dong-Han \cite{CDH23} obtained interior Hessian estimates for $0\leq l<k<n$ with $f=f(x)$. When $\tau> 1$, Xiang-Xiong-Yao \cite{XXY26} derived interior Hessian estimates for $0\leq l<k\leq n$ with the right hand function $f(x,u,Du)$.

A key structural property available in the range $k<n$ is the following inequality
$$\frac{\partial [\frac{\sigma_k(\eta)}{\sigma_l(\eta)}]}{\partial \lambda_i}\geq C(n,k,l)\sum_j \frac{\partial [\frac{\sigma_k(\eta)}{\sigma_l(\eta)}]}{\partial \lambda_j},$$
where $\eta=(\eta_1,\cdots, \eta_n)\in \Gamma_k$, $\eta_i=\sum_{j\neq i}\lambda_j$. This inequality ensures the uniform ellipticity of general Hessian quotient operators. However, it generally fails when $k=n$, making the interior Hessian estimates considerably more difficult.

In this paper, we establish the Hessian estimate for the case $k=n,l=n-1$. To overcome the lack of uniform ellipticity, we adapt the separation-propagation argument in \cite{LW261,LW262} to derive the doubling inequality, and then complete the proof by applying a generalization of Savin's small perturbation theorem.

\begin{theorem}\label{Thm120401}
Suppose that $u\in C^4(B_2(0))$ is an admissible solution to the general Hessian quotient equations
\begin{align}
\frac{\sigma_n}{\sigma_{n-1}}(U)=f(x,u,Du),\quad U=\triangle uI-D^2u>0,
\end{align}
satisfying $\|u\|_{C^1(B_2(0))}\leq M$. Let $n\geq 2$, $f\in C^2(B_2(0)\times [-M,M]\times B_M(0))$ be convex in $Du$ variable and $f\geq f_0>0$.
Then
\begin{eqnarray*}
|D^2u(0)|\leq C,
\end{eqnarray*}
where $C$ depends on $n,f_0, M, \|f\|_{C^2}$.
\end{theorem}

%Then we show that structural assumptions on the dependence of $f$ on the gradient variable $Du$ are indispensable through the construction of an explicit counterexample.
Without convexity in $Du$, the estimate will fail even for uniformly convex solutions with a fixed smooth right-hand side.
\begin{remark}\label{re121501}
For $n\ge2$, there exists a fixed function $f(Du_\varepsilon)\in C^\infty(\mathbb{R}^n)$ and a sequence of smooth functions $u_\varepsilon$ in $B_1$, $0<\varepsilon\le1$ satisfying
\begin{equation}\label{eq121503}
 \frac{\sigma_n}{\sigma_{n-1}}(U_\varepsilon)=f(Du_\varepsilon),\qquad
  U_\varepsilon=(\Delta u_\varepsilon)I-D^2u_\varepsilon>0
 \quad\text{in}\,\,B_2.
\end{equation}
Then the following properties hold:\\
(1)\,For each $0<\varepsilon\le1$, we have $D^2u_\varepsilon\geq I/6$ in $B_2(0)$ and $\|u_\varepsilon\|_{C^1(B_2)}\leq C(n)$;\\
(2)\,$\inf_{\mathbb R^n} f>0$ and $\|f\|_{C^2(\mathbb R^n)}\leq C(n)$;\\
(3)\,$(u_\varepsilon)_{11}(0)\to\infty$ as $\varepsilon\rightarrow 0$.
\end{remark}

The rest of the paper is organized as follows. In Section 2, we establish a new concavity inequality for general Hessian quotient equations and derive the Jacobi inequality. In Section 3, we adapt the separation-propagation argument. Section 4 is devoted to the doubling inequality. In Section 5, we complete the proof of Theorem \ref{Thm120401} by applying Fan's extension
of Savin's small perturbation theorem. In section 6, we finally construct a counterexample showing that the convexity assumption on $f$ with respect to $Du$ cannot be dropped.

%%%%%%%%%%%%%%%%%%%%%%%%%%%%%%%%%%%%%%%%%%%%%%%%%%%%%%%%%%%%%%%%%%%%%%%%%%%%%%%%%%%%%%%%%%%%%%%%%%%%%%%%%%%%%%%%%%%%%%%%%%%%%%%%%%%%%%%%%%%%%%%%%%%%%%%%%%%%%%%%%%%%
\section{The Jacobi inequality}
In this section, we first introduce some basic properties of Hessian quotient equations, then we prove the Jacobi inequality for admissible solutions.  For convenience, we denote $F^{ij}=\frac{\partial F}{\partial u_{ij}}$, $\widetilde{F}^{ij}=\frac{\partial F}{\partial U_{ij}}$ and
\begin{align}\label{eq120402}
F(D^2u)=\widetilde{F}(U)=\frac{\sigma_n}{\sigma_{n-1}}(U)=\frac{1}{tr (U^{-1})}=f(x,u,Du).
\end{align}
Let $\lambda=(\lambda_{1},\lambda_{2},\cdots,\lambda_{n})$, $\eta=(\eta_{1},\eta_{2},\cdots,\eta_{n})$ are eigenvalue vectors of matrix $D^{2}u$ and $U=\triangle uI-D^{2}u$, respectively. Then $\eta_i=\sum_{j=1}^n \lambda_j-\lambda_i$. 

\begin{lemma}\label{le3}
Let $u\in C^2(B_2(0))$ be an admissible solution to equation \eqref{eq120402}. Choose a suitable orthonormal coordinate such that $D^2u(x_0)$ is diagonal with $\lambda_1\geq\lambda_2\geq\cdots\geq\lambda_n$. If $U\in \Gamma_n$,  we have

\text{(1)}
$0<\eta_1\leq\eta_2\leq\cdots\leq\eta_n$, $f\leq \eta_1\leq nf$;

\text{(2)}
$F^{11}\leq F^{22}\leq\cdots\leq F^{nn}$, $\widetilde{F}^{11}\geq \widetilde{F}^{22}\geq\cdots\geq \widetilde{F}^{nn}$;

\text{(3)}
$|\lambda_i|\leq C_n\triangle u$ for $1\leq i\leq n$;

\text{(4)}
$\frac{n-1}{n}\leq \sum_i F^{ii}\leq n-1;$

\text{(5)}
$\sum_i F^{ii}\lambda_i=\sum_i \widetilde{F}^{ii}\eta_i=f$;

%\text{(6)}
%$\widetilde{F}^{ii}=\frac{f}{\eta_i^2}$, $F^{ii}=f^2\sum_{j\neq i}\frac{1}{\eta_j^2};$

\text{(6)}
For $i\geq 2$, we have $F^{ii}\geq \widetilde{F}^{11}\geq \frac{1}{n^2}.$
\end{lemma}
\begin{proof}
The proof is similar with \cite{CDH23,CTX21,XXY26}, we omit it here.
\end{proof}

%\begin{proof}
%Here we only prove and (6). By \eqref{eq120402}
%\begin{align*}
%\widetilde{F}^{ii}=\frac{\partial}{\partial \eta_i}\left(\sum_k\frac{1}{\eta_k}\right)^{-1}=\frac{f^2}{\eta_i^2},
%\end{align*}
%then
%$$F^{ii}=\sum_j \widetilde{F}^{ii}-\widetilde{F}^{ii}=f^2\sum_{j\neq i}\frac{1}{\eta_j^2}.$$
%For $i\geq 2$, we have
%$$F^{ii}= f^2\sum_{j\neq i}\frac{1}{\eta_j^2}\geq \frac{f^2}{\eta_1^2}\geq \frac{1}{n^2}.$$
%\end{proof}

Now we introduce a new concavity inequality for general Hessian equations \eqref{eq120402} with respect to $U=\triangle uI-D^2u$.
\begin{lemma}\label{le120701}
Let $n\geq 2$ and $u\in C^3(B_2)$ be admissible solutions to equation \eqref{eq120402} with $U\in \Gamma_n$.  Assume that $f\in C^2$ be a positive function, then
\begin{align*}
-\frac{1}{\triangle u}\sum_{i,j,r,s,k}\widetilde{F}^{ij,rs}U_{ijk}U_{rsk}\geq \sum_k \sum_{i\neq k} \frac{2 \triangle u \widetilde{F}^{ii}}{\eta_i+\eta_k^2/(\eta_i+\eta_k)}\left[(\log \triangle u)_k-\frac{\eta_i}{\triangle u}\partial_k(\log f)\right]^2.
\end{align*}
\end{lemma}
\begin{proof}
Let $X$ be an $n\times n$ symmetric matrix and
$$D\widetilde{F}(U)[X]=\frac{d}{dt}\widetilde{F}(U+tX)|_{t=0},\quad D^2\widetilde{F}(U)[X,X]=\frac{d^2}{dt^2}\widetilde{F}(U+tX)|_{t=0}.$$
%$$D\widetilde{F}(U)[X]=\frac{d}{dt}\widetilde{F}(U+tX)|_{t=0}=\widetilde{F}^{ij}X_{ij},$$
%$$D^2\widetilde{F}(U)[X,X]=\frac{d^2}{dt^2}\widetilde{F}(U+tX)|_{t=0}=\widetilde{F}^{ij,rs}X_{ij}X_{rs}.$$
A direct calculation for equation \eqref{eq120402} yields
\begin{align}
D\widetilde{F}(U)[X]=&\,f^2tr(U^{-1}XU^{-1}),\label{eq120704}\\
-D^2\widetilde{F}(U)[X,X]=&\,2f^2tr(U^{-1}XU^{-1}XU^{-1})-2f^3[tr(U^{-1}XU^{-1})]^2.\label{eq120705}
\end{align}
From the homogeneity of $\widetilde{F}$, we get
\begin{align}\label{eq120701}
D\widetilde{F}(U+tX)[U+tX]=\widetilde{F}(U+tX),
\end{align}
thus differentiating \eqref{eq120701} at $t=0$ gives $D^2 \widetilde{F}(U)[U,X]=0$. Differentiate equation \eqref{eq120402}
$$D\widetilde{F}(U)[U_k]=\widetilde{F}^{ij}U_{ijk}=\partial_kf=f\partial_k(\log f)=D\widetilde{F}(U)[U]\partial_k(\log f).$$
Let $W^{(k)}=U_k-U\partial_k(\log f)$, then we get
\begin{align}\label{eq120702}
D\widetilde{F}(U)[W^{(k)}]=D\widetilde{F}(U)[U_k]-D\widetilde{F}(U)[U]\partial_k(\log f)=0,
\end{align}
and
\begin{equation}\label{eq120703}
\begin{aligned}
D^2\widetilde{F}(U)[U_k,U_k]
=&\,D^2\widetilde{F}(U)[W^{(k)}+U\partial_k(\log f),W^{(k)}+U\partial_k(\log f)]\\
=&\,D^2\widetilde{F}(U)[W^{(k)},W^{(k)}]+2D^2\widetilde{F}(U)[U,W^{(k)}]\partial_k(\log f)\\
&\,+[\partial_k(\log f)]^2D^2\widetilde{F}(U)[U,U]\\
=&\,D^2\widetilde{F}(U)[W^{(k)},W^{(k)}].
\end{aligned}
\end{equation}
Substitute \eqref{eq120704}, \eqref{eq120705}, \eqref{eq120702} into \eqref{eq120703}
\begin{equation}\label{eq120706}
\begin{aligned}
-D^2\widetilde{F}(U)[U_k,U_k]
%=&\,-D^2\widetilde{F}(U)[W^{(k)},W^{(k)}]\\
%=&\,2f^2tr\left(U^{-1}W^{(k)}U^{-1}W^{(k)}U^{-1}\right)-2f^3[tr(U^{-1}W^{(k)}U^{-1})]^2\\
=&\,2f^2tr\left(U^{-1}W^{(k)}U^{-1}W^{(k)}U^{-1}\right)-2f^{-1}\left(D\widetilde{F}(U)[W^{(k)}]\right)^2\\
=&\,2f^2tr\left(U^{-1}W^{(k)}U^{-1}W^{(k)}U^{-1}\right).
\end{aligned}
\end{equation}
Choose a suitable coordinate system such that $D^2u$ is diagonal at $x_0$ with $\lambda_1\geq \cdots \geq  \lambda_n$. At $x_0$, we have
$$W^{(k)}_{ii}-W^{(i)}_{ik}=(\triangle u)_k-\eta_i\partial_k(\log f),\quad i\neq k,$$
then
\begin{align*}
-\sum_kD^2\widetilde{F}(U)[U_k,U_k]
=&\,2f^2\sum_k\left[\sum_i\frac{(W^{(k)}_{ii})^2}{\eta_i^3}+\sum_{i<j}\frac{\eta_i+\eta_j}{\eta_i^2\eta_j^2}(W^{(k)}_{ij})^2\right]\\
\geq&\,2f^2\sum_k\sum_{i\neq k}\left[\frac{(W^{(k)}_{ii})^2}{\eta_i^3}+\frac{\eta_i+\eta_k}{\eta_i^2\eta_k^2}(W^{(i)}_{ik})^2\right].
\end{align*}
By using the inequality $ax^2+by^2\geq \frac{(x-y)^2}{a^{-1}+b^{-1}}$, we derive
\begin{align*}
2f^2\left[\frac{(W^{(k)}_{ii})^2}{\eta_i^3}+\frac{\eta_i+\eta_k}{\eta_i^2\eta_k^2}(W^{(i)}_{ik})^2\right]
=&\,2\widetilde{F}^{ii}\left[\frac{(W^{(k)}_{ii})^2}{\eta_i}+\frac{(W^{(i)}_{ik})^2}{\eta_k^2/(\eta_i+\eta_k)}\right]\\
\geq&\,2\widetilde{F}^{ii}\frac{1}{\eta_i+\eta_k^2/(\eta_i+\eta_k)}\left[W^{(k)}_{ii}-W^{(i)}_{ik}\right]^2\\
=&\,2\widetilde{F}^{ii}\frac{\left[(\triangle u)_k-\eta_i\partial_k(\log f)\right]^2}{\eta_i+\eta_k^2/(\eta_i+\eta_k)}.
\end{align*}
It follows that
\begin{align*}
-\frac{\sum_kD^2\widetilde{F}(U)[U_k,U_k]}{\triangle u}
\geq&\, \frac{2}{\triangle u}\sum_k\sum_{i\neq k}\frac{\widetilde{F}^{ii}\left[(\triangle u)_k-\eta_i\partial_k(\log f)\right]^2}{\eta_i+\eta_k^2/(\eta_i+\eta_k)}\\
=&\,\sum_k\sum_{i\neq k}\frac{2\triangle u\widetilde{F}^{ii}}{\eta_i+\eta_k^2/(\eta_i+\eta_k)}\left[(\log \triangle u)_k-\frac{\eta_i\partial_k(\log f)}{\triangle u}\right]^2.
\end{align*}
\end{proof}

Next we prove the Jacobi inequality of general Hessian quotient equations \eqref{eq120402}.
\begin{theorem}\label{thm121401}
Let $f$ and $u$ be as in Theorem \ref{Thm120401}. If $\triangle u\geq K$ and $\sum_{i,j,k}F^{ij}u_{ki}u_{kj}\leq \delta (\triangle u)^2$ with $K=\max\left\{1, 10n\sup f, \frac{10}{3}n\sqrt{n-1}\sup f\right\}$, $\delta=\frac{1}{100n^2}$, then
$$L(\log \triangle u)\geq \frac{1}{4}\sum_{i,j}F^{ij}(\log \triangle u)_i(\log \triangle u)_j-C_J,$$
where $L=F^{ij}\partial_{ij}-f_{p_j}\partial_j$, $C_J$ is a constant depending on $n, M, \|f\|_{C^2}$.
\end{theorem}
\begin{proof}
Differentiating equation \eqref{eq120402} with respect to $x_k$, we obtain
\begin{align*}
Lu_k=&\,F^{ij}u_{ijk}-f_{p_j}u_{jk}=f_k+f_zu_k,\\
Lu_{kk}%=&\,F^{ij}u_{ijkk}-f_{p_j}u_{jkk}\\
%=&\,\widetilde{F}^{ij}U_{ijkk}-f_{p_j}u_{jkk}\\
=&\,\partial_{kk}f-\widetilde{F}^{ij,rs}U_{ijk}U_{rsk}-f_{p_j}u_{jkk}.
\end{align*}
Choose a suitable coordinate such that $D^2u$ is diagonal at $x_0$ with $\lambda_1\geq \cdots \geq  \lambda_n$. At $x_0$, the assumption $D^2_{pp} f\geq 0$ gives
\begin{align*}
L(\triangle u)=&\,-\sum_{i,j,k}\widetilde{F}^{ij,rs}U_{ijk}U_{rsk}+f_z\triangle u+\sum_k(f_{kk}+2f_{kz}u_k+f_{zz}u_k^2)\\
&\,+2\sum_k(f_{kp_k}+f_{zp_k}u_k)u_{kk}+\sum_kf_{p_kp_k}u_{kk}^2\\
\geq&\,-\sum_{i,j,k}\widetilde{F}^{ij,rs}U_{ijk}U_{rsk}-C\triangle u.
\end{align*}
From Lemmma \ref{le120701}
\begin{equation}\label{eq120707}
\begin{aligned}
L(\log \triangle u)=&\,\frac{L(\triangle u)}{\triangle u}-\sum_{i,j}F^{ij}(\log \triangle u)_i(\log \triangle u)_j\\
\geq&\,-\frac{1}{\triangle u}\sum_{i,j,r,s,k}\widetilde{F}^{ij,rs}U_{ijk}U_{rsk}-\sum_{i,j}F^{ij}(\log \triangle u)_i(\log \triangle u)_j-C\\
\geq&\, \sum_k\sum_{i\neq k}\frac{2\triangle u\widetilde{F}^{ii}}{\eta_i+\eta_k^2/(\eta_i+\eta_k)}\left[(\log \triangle u)_k-\frac{\eta_i}{\triangle u}\partial_k(\log f)\right]^2\\
&\,-\sum_{i,j}F^{ij}(\log \triangle u)_i(\log \triangle u)_j-C.
\end{aligned}
\end{equation}
Define
\begin{align*}
I=\sum_k \sum_{i\neq k} \frac{2 \triangle u \widetilde{F}^{ii}}{\eta_i+\eta_k^2/(\eta_i+\eta_k)}\left[(\log \triangle u)_k-\frac{\eta_i}{\triangle u}\partial_k(\log f)\right]^2,
\end{align*}
then we divide the following proof into two cases based on whether $k$ is equal to $1$.

$\mathbf{Case\,1:}$ When $k=1, i\neq 1$. By Lemma \ref{le3} and the assumption $\sum_{i,j,k}F^{ij}u_{ki}u_{kj}\leq \delta (\triangle u)^2$
$$\frac{1}{n^2}u_{ii}^2\leq \sum_j F^{jj}u_{jj}^2\leq \delta (\triangle u)^2,\quad \text{for}\,\,i\geq 2,\,i\neq k,$$
thus $|\lambda_i|\leq n\sqrt{\delta}\triangle u$ for $i\geq 2, i\neq k$.
%Without loss of generality, we assume $\triangle u\geq K$, otherwise the Hessian estimate is done.
By choosing $K\geq 10n\sup f$ and $\delta=\frac{1}{100n^2}$, we have
$$-\frac{1}{10}\triangle u\leq \lambda_i\leq \frac{1}{10}\triangle u,\quad \frac{9}{10}\triangle u\leq \eta_i\leq \frac{11}{10}\triangle u,\quad\text{for}\,\, i\geq 2,$$
$$f_0\leq\eta_1\leq n \sup f\leq \frac{1}{10}\triangle u,$$
then
$$\frac{5}{3}\widetilde{F}^{ii}\leq\frac{2 \triangle u \widetilde{F}^{ii}}{\eta_i+\eta_k^2/(\eta_i+\eta_k)}\leq \frac{20}{9}\widetilde{F}^{ii}.$$
The inequality $(a-b)^2\geq \frac{5}{6}a^2-5b^2$ gives
\begin{equation}
\begin{aligned}
I=&\, \sum_{i\neq 1} \frac{2 \triangle u \widetilde{F}^{ii}}{\eta_i+\eta_1^2/(\eta_i+\eta_1)}\left[(\log \triangle u)_1-\frac{\eta_i}{\triangle u}\partial_1(\log f)\right]^2\\
\geq&\, \sum_{i\neq 1}\left[\frac{25}{18}\widetilde{F}^{ii}(\log \triangle u)_1^2-\frac{100}{9}\widetilde{F}^{ii}\left(\frac{\eta_i\partial_1(\log f)}{\triangle u}\right)^2 \right]\\
\geq&\, \frac{25}{18}F^{11}(\log \triangle u)_1^2-CF^{11}(\triangle u)^2\\
\geq&\, \frac{25}{18}F^{11}(\log \triangle u)_1^2-C,
\end{aligned}
\end{equation}
where $F^{11}=\sum_{i\neq 1}\widetilde{F}^{ii}=\sum_{i\neq 1}\frac{f^2}{\eta_i^2}\leq C(\triangle u)^{-2}$.

$\mathbf{Case\,2:}$ When $k\neq 1$, $i\neq k$, we have
\begin{align*}
I%=&\,\sum_{k\neq1} \sum_{i\neq k} \frac{2 \triangle u \widetilde{F}^{ii}}{\eta_i+\eta_k^2/(\eta_i+\eta_k)}\left[(\log \triangle u)_k-\frac{\eta_i}{\triangle u}\partial_k(\log f)\right]^2\\
\geq&\,\sum_{k\neq1}\frac{2 \triangle u \widetilde{F}^{11}}{\eta_1+\eta_k^2/(\eta_1+\eta_k)}\left[(\log \triangle u)_k-\frac{\eta_1}{\triangle u}\partial_k(\log f)\right]^2.
\end{align*}
Since $\eta_1+\frac{\eta_k^2}{\eta_1+\eta_k}=\eta_k+\frac{\eta_1^2}{\eta_k+\eta_1}$, then we similarly verify that
\begin{align*}
I
\geq &\,\sum_{k\neq 1}\left[\frac{25}{18}\widetilde{F}^{11}(\log \triangle u)_k^2-\frac{100}{9}\widetilde{F}^{11}\left(\frac{\eta_1\partial_k(\log f)}{\triangle u}\right)^2 \right]\\
%\geq &\,\sum_{k\neq 1}\left[\frac{25}{18}\widetilde{F}^{11}(\log \triangle u)_k^2-C\widetilde{F}^{11}\right]\\
\geq&\,\frac{25}{18}\sum_{k\neq 1}\widetilde{F}^{11}(\log \triangle u)_k^2-C.
\end{align*}
If $K\geq \max\{10n\sup f, \frac{10}{3}n\sqrt{n-1}\sup f\}$, we have
$$F^{11}=\sum_{i\neq 1}\frac{f^2}{\eta_i^2}\leq \frac{100(n-1)(\sup f)^2}{81(\triangle u)^2}\leq \frac{1}{9n^2}\leq \frac{1}{9}\widetilde{F}^{11},$$
which implies $F^{kk}\leq \frac{10}{9}\widetilde{F}^{11}$ for $k\neq 1$. Therefore, $I\geq\frac{5}{4}\sum\limits_{k\neq 1}F^{kk}(\log \triangle u)_k^2-C$ in case 2.
Finally, we conclude that
\begin{align*}
L(\log \triangle u)%\geq&\,-\frac{1}{\triangle u}\sum_{i,j,r,s,k}\widetilde{F}^{ij,rs}U_{ijk}U_{rsk}-\sum_{i}F^{ii}(\log \triangle u)_i^2-C\\
\geq&\,\frac{25}{18}F^{11}(\log \triangle u)_1^2+\frac{5}{4}\sum_{k\neq 1}F^{kk}(\log \triangle u)_k^2-\sum_{i}F^{ii}(\log \triangle u)_i^2-C\\
\geq&\,\frac{1}{4}\sum_{i}F^{ii}(\log \triangle u)_i^2-C_J.
\end{align*}
%where $C_J$ depends on $n, \max f, \|u\|_{C^1}, \|f\|_{C^2}$.
\end{proof}

\begin{remark}\label{re121401}
Without the condition $\sum_{i,j,k}F^{ij}u_{ki}u_{kj}\leq \delta (\triangle u)^2$, the following inequality holds
\begin{equation*}
\begin{aligned}
L(\log \triangle u)
%\geq&\,-\frac{1}{\triangle u}\sum_{i,j,r,s,k}\widetilde{F}^{ij,rs}U_{ijk}U_{rsk}-\sum_{i,j}F^{ij}(\log \triangle u)_i(\log \triangle u)_j-C\\
\geq&\,-\sum_{i,j}F^{ij}(\log \triangle u)_i(\log \triangle u)_j-C.
\end{aligned}
\end{equation*}
\end{remark}

%%%%%%%%%%%%%%%%%%%%%%%%%%%%%%%%%%%%%%%%%%%%%%%%%%%%%%%%%%%%%%%%%%%%%%%%%%%%%%%%%%%%%%%%%%%%%%%%%%%%%%%%%%%%%%%%%%%%%%%%%%%%%%%%%%%%%%%%%%%%%%%%%%%%%%%%%%%%%%%%%%%%
\section{Uniform separation}
In this section, we introduce a global extension of the original operator $\widetilde{F}$ on the space of all symmetric matrices.  Consider a new operator
$$\overline{F}(V)=\inf_{P\geq 0, trP=1}tr(P^2V)$$
for any $n\times n$ symmetric matrix $V$. When $V>0$, the matrix Cauchy-Schwarz inequality gives $tr(P^2V)\geq \frac{1}{tr(V^{-1})}$, and equality is attained at $P=\frac{V^{-1}}{tr(V^{-1})}$. This means that
$$\overline{F}(V)=\widetilde{F}(V)=\frac{1}{tr V^{-1}}, \quad (V>0).$$
It's easy to verify that $\overline{F}$ is concave and degenerate elliptic.  For $0\leq\varepsilon<1$, define
$$F_\varepsilon(D^2v)=\overline{F}(V_\varepsilon),\quad V_\varepsilon=(1+\varepsilon)tr(D^2v)I-D^2v.$$
For each $P\geq 0$ with $trP=1$, the matrix $(1+\varepsilon)tr(P^2)I-P^2$ has eigenvalues between $\frac{\varepsilon}{n}$ and $1+\varepsilon$, this follows that
$$\frac{\varepsilon}{n}tr N\leq F_\varepsilon(D^2v+N)-F_\varepsilon(D^2v)\leq (1+\varepsilon)tr N$$
for every Hessian matrix $D^2v$ and $N\geq 0$. Moreover, for every symmetric matrix $N'$
\begin{align}
\|F_\varepsilon(D^2v+N')-F_\varepsilon(D^2v)\|\leq (2n+1)\|N'\|_{op}.
\end{align}
And we have
\begin{align}
F_\varepsilon(D^2v+tI)-F_\varepsilon(D^2v)\geq \frac{(n-1)t}{n}, \quad t\geq 0.\label{eq121205}
\end{align}

Next we consider a Lipschitz extension of $f(x,u,p)$ from $|p|\leq M$ to all of $\mathbb{R}^n$. Set
$$\widehat{h}(x,p)=\sup_{|q|\leq M}\{f(x,u,q)+D_pf(x,u,q)(p-q)\}.$$
For every $p$, we have $\widehat{h}(x,p)\leq \sup f+|D_p f|(|p|+M)\leq \sup f+L(|p|+M)$ and $Lip_p\widehat{h}\leq L_p$. %$|\widehat{h}(x,p)-\widehat{h}(x,p')|\leq |D_p f||p-p'|$.
Denote
$$h(x,p)=\max\left\{\widehat{h}(x,p), \frac{f_0}{2}, C_f\left(\sqrt{1+|p|^2}-\sqrt{1+M^2}\right)\right\}, \quad C_f=2(1+L_p).$$
Choose $M_1=\max\left\{M,\frac{\sup f+L_pM+C_f\sqrt{1+M^2}}{C_f-L_p}\right\}$.
When $|p|\geq M_1$, we have
$$C_f\left(\sqrt{1+|p|^2}-\sqrt{1+M^2}\right)\geq \widehat{h}(x,p),$$
thus $h(x,p)$ is independent of $x$ there. %When $|p|\leq M_1$, we have $h(x,p)=\max\{\widehat{h}(x,p), \frac{f_0}{2}\}$, then $h(x,p)$ is Lipschitz in $p$.
Hence, we conclude that $h(x,p)$ satisfies that $h(x,p)=f(x,u,p)$ for $|p|\leq M$, $h(x,p)\geq \frac{f_0}{2}$, and $|h(x,p)-h(x',p')|\leq C_x|x-x'|+C_p|p-p'|$,
where $C_x$, $C_p$ are uniform Lipschitz constants of $x$ and $p$, respectively. Moreover, $h(x,p)$ is convex in $p$.
Next we smooth out $h(x,p)$ by using a convolution while preserving its properties, and the smooth function $h_j(x,p)$ satisfies
$$|h_j(x,p)-h(x,p)|\leq \frac{C_x+C_p}{j}=e_j.$$
%Choose a cut off function $\xi_1(x)=\phi\left(\frac{|x-y|^2-r^2/4}{5r^2/16}\right)$, where $0<r<\frac{R}{8}$, $\phi(t)$ is a smooth non-increasing function satisfies $\phi=1$ when $t\in (-\infty,0]$ and $\phi=0$ when $t\in [1,\infty)$. Thus $\xi_1=1$ in $\overline{B}_{r/2}(y)$, $\xi_1=0$ in $\overline{B}_{3r/4}(y)^c$, $\xi_1\in (0,1)$ in $\overline{B}_{3r/4}(y)\setminus B_{r/2}(y)$.

Fix $y\in B_1$, $0<R<\frac{1}{2}$, $0<r<\frac{R}{8}$, and choose a cut off function $\xi_1\in C_0^{\infty}(B_2)$ such that $0\leq \xi_1\leq 1$, $\xi_1=1$ in $\overline{B}_{r/2}(y)$, supp $\xi_1 \Subset B_{3r/4}(y)$ and $\|D\xi_1\|_{L^\infty}\leq Cr^{-1}$. For a sufficiently large $j$, consider
\begin{equation}\label{eq120801}
\left\{
\begin{aligned}
  &F_\varepsilon(D^2v)=h_j(x,Dv)+v-u-a_2\xi_1(x)-e_j,\quad &\text{in}\,\,B_R(y),\\
  &v=u,\quad &\text{on}\,\,\partial B_R(y),
\end{aligned}
\right.
\end{equation}
where $a_2=\frac{f_0}{16}$, $0<e_j\leq \min\{1,\frac{f_0}{8}\}$, $0<\varepsilon\leq \min\{\frac{1}{2},\frac{1}{1+\sup_{\overline{B}_R(y)}\triangle u}\}$. We first prove the following lemma about the comparison solution $v$.
\begin{lemma}\label{le121301}
Let $y\in B_1(0)$, $0<R\leq \min\{\frac{1}{4}, \frac{n-1}{4n(C_p+1)}\}$, $0<r<\frac{R}{8}$. There exist a viscosity solution $v$ in $\overline{B}_R(y)$ satisfying problem \eqref{eq120801}. Moreover
$$0\leq v-u\leq C_0(R^2-|x-y|^2),\quad  Lip_{\overline{B}_R(y)}v\leq C_v,$$
where $C_0=\frac{n(4+a_2)}{n-1}$ and $C_v$ is a positive constant depending on $n,r,R, M, \|f\|_{C^2}$.
\end{lemma}
\begin{proof}
Since $U>0$ and
\begin{align*}
F_\varepsilon(D^2u)=\overline{F}(U+\varepsilon\triangle uI)\geq\overline{F}(U)=f(x,u,p)\geq h_j(x,p)-a_2\xi_1(x)-e_j,
\end{align*}
thus $u$ is the subsolution. Set $\overline{v}=u+C_0(R^2-|x-y|^2)$, then $\overline{v}-u\geq 0$ in $B_R(y)$ and $\overline{v}=u$  on $\partial B_R(y)$. From  $0<\varepsilon\leq \min\{\frac{1}{2},\frac{1}{1+\sup_{\overline{B}_R(y)}\triangle u}\}$ and $P=\frac{U^{-1}}{tr(U^{-1})}$, we get
\begin{align*}
F_\varepsilon(D^2u)\leq tr(P^2(U+\varepsilon\triangle uI))\leq f(x,u,p)+\varepsilon\triangle u\leq f(x,u,p)+1,
\end{align*}
%we obtain $0\leq F_\varepsilon(D^2u)-f(x,u,p)\leq \varepsilon\triangle u$.
then
\begin{equation}\label{eq121101}
\begin{aligned}
F_\varepsilon(D^2\overline{v})=F_\varepsilon(D^2u-2C_0I)
%\leq&\, F_\varepsilon(D^2u)-\frac{2(n-1)C_0}{n}\\
\leq f(x,u,p)+1-\frac{2(n-1)C_0}{n}.
\end{aligned}
\end{equation}
On the other hand
\begin{equation*}
\begin{aligned}
h_j(x,D\overline{v})\geq h_j(x,Du)-2C_0C_pR\geq f(x,u,Du)-e_j-2C_0C_pR,
\end{aligned}
\end{equation*}
which follows
\begin{equation}\label{eq121102}
\begin{aligned}
h_j(x,D\overline{v})+\overline{v}-u-a_2\xi_1-e_j
\geq&\, h_j(x,D\overline{v})-a_2-e_j\\
\geq&\, f(x,u,Du)-2e_j-2C_0C_pR-a_2.
\end{aligned}
\end{equation}
Combine \eqref{eq121101} and \eqref{eq121102} and choose $R\leq \min\{\frac{1}{4}, \frac{n-1}{4n(C_p+1)}\}$, $C_0=\frac{n(4+a_2)}{n-1}$
$$F_\varepsilon(D^2\overline{v})\leq h_j(x,D\overline{v})+\overline{v}-u-a_2\xi_1-e_j.$$
%\begin{align*}
%F_\varepsilon(D^2\overline{v})
%\leq&\, f(x,u,Du)+1-\frac{2(n-1)C_0}{n}\\
%\leq&\, f(x,u,Du)-2e_j-2C_0C_pR-a_2\\
%\leq&\, h_j(x,D\overline{v})+\overline{v}-u-a_2\xi_1-e_j,
%\end{align*}
%where $R\leq \min\{\frac{1}{4}, \frac{n-1}{4n(C_p+1)}\}$, $C_0=\frac{n(4+a_2)}{n-1}$. 、
Then $\overline{v}$ is the supersolution.
For fixed $\varepsilon$ and $j$, the operator
$$G_{\varepsilon,j}(x,z,p,H)=-F_\varepsilon(H)+h_j(x,p)+z-u-a_2\xi_1(x)-e_j$$
is continuous, uniformly elliptic, strictly increasing in $z$ and globally Lipschitz in $p$. The comparison principle and Perron's method (see \cite{CIL92}, Theorem 3.3 and Theorem 4.1) therefore give a unique viscosity solution $v$ in $\overline{B}_R(y)$. Hence we conclude $u\leq v\leq \overline{v}$ and $0\leq v-u\leq C_0(R^2-|x-y|^2)$ in $\overline{B}_R(y)$.

Consider a region $\Omega_b=\{x\in B_R(y), x+b\in  B_R(y)\}$, $b\in \mathbb{R}^n$.
%The next step is to prove $v(x+b)-v(x)\leq C_v|b|$ for $x+b, x \in \overline{B}_R(y)$.
When $x\in \partial B_R(y)$, $v(x)=u(x)$, thus
\begin{align*}
v(x+b)-v(x)\leq u(x+b)+C_0(R^2-|x+b-y|^2)-u(x)\leq (M+2C_0R)|b|.
\end{align*}
When $x+b\in \partial B_R(y)$, $v(x+b)=u(x+b)$ gives
\begin{align*}
v(x+b)-v(x)=u(x+b)-v(x)\leq u(x+b)-u(x)\leq M|b|.
\end{align*}
Then we derive $v(x+b)-v(x)\leq (M+2C_0R)|b|$ on $\partial \Omega_b$. Let $v_b=v(x)+C_v|b|$ and $C_v=1+\max\{M+2C_0R,C_x+M+a_2\|D\xi_1\|_{L^\infty}\}$. If $\psi$ touches $v_b=v+C_v|b|$ from below at $x\in\Omega_b$, then $\psi-C_v|b|$ touches $v$ from below there. Consequently
\begin{align*}
 &\,F_\varepsilon(D^2\psi)-h_j(x+b,D\psi)-v_b(x)+u(x+b)+a_2\xi_1(x+b)+e_j\\
 \leq&\, h_j(x,D\psi)-h_j(x+b,D\psi)+u(x+b)-u(x)\\
 &\,-C_v|b|+a_2[\xi_1(x+b)-\xi_1(x)]\\
 \leq&\, (C_x+M+a_2\|D\xi_1\|_\infty-C_v)|b|\\
 \leq&\,0.
\end{align*}
Hence $v_b$ is a supersolution, this means $v(x+b)\leq v(x)+C_v|b|$. It follows that $Lip_{\overline{B}_R(y)}v\leq C_v$.
\end{proof}
%添加v的正则性
The interior $C^{1,\alpha}$ estimates for uniformly elliptic equations yields $v\in C^{1,\alpha}_{\mathrm{loc}}(B_R)$, where $0<\alpha<1$ is the H\"{o}lder exponent. For each fixed $\varepsilon, j$, the the operator $F_\varepsilon$ is concave and uniformly elliptic. Since the right-hand side of \eqref{eq120801} is  locally H\"{o}lder continuous, then the Evans-Krylov theorem  yields $v\in C^{2,\alpha}_{\mathrm{loc}}(B_R)$, more details can be referred in \cite{CC95}. Moreover, $F_\varepsilon(D^2v)\geq \frac{f_0}{2}-a_2-e_j\geq \frac{f_0}{4}$ implies $(1+\varepsilon)\triangle v\,I-D^2v>0$. Hence, we obtain $v\in C^{3,\alpha}_{\mathrm{loc}}(\Omega)$ by applying Schauder theory.
Next we quantify the separation between $v$ and $u$.

\begin{theorem}
Let $v$ be the solution in Lemma \ref{le121301}. There exists a constant $c_0>0$ depending on $n,r,R, f_0, M, \|f\|_{C^2}$ such that
$$v-u\geq c_0\quad \text{in}\,\, B_{R/4}(y).$$
\end{theorem}
\begin{proof}
$\mathbf{Step\,1:}$ Choose a cut off function $\xi_2(x)\in C_0^\infty (B_2)$ such that $0\leq \xi_2\leq 1$ in $B_2$, $\xi_2=1$ in $\overline{B}_{r/4}(y)$, supp $\xi_2 \Subset B_{3r/8}(y)$ and $\|D\xi_2\|_{L^\infty}\leq Cr^{-1}$, $\|D^2\xi_2\|_{L^\infty}\leq Cr^{-2}$. In $B_{r/2}(y)$, $\xi_1=1$, thus
\begin{align*}
h_j(x,Du+\alpha D\xi_2)+\alpha \xi_2-a_2\xi_1-e_j
\leq&\, h_j(x,Du)+\alpha C_p \|D\xi_2\|_{L^\infty}+\alpha-a_2-e_j\\
\leq&\, f(x,u,Du)+\alpha(C_p \|D\xi_2\|_{L^\infty}+1)-a_2.
\end{align*}
For a sufficiently small constant $\alpha>0$, we have
\begin{align*}
F_\varepsilon(D^2u+\alpha D^2\xi_2)
\geq&\, f(x,u,Du)-(2n+1)\alpha\|D^2\xi_2\|_{L^\infty}\\
\geq&\, f(x,u,Du)+\alpha(C_p \|D\xi_2\|_{L^\infty}+1)-a_2\\
\geq&\,h_j(x,Du+\alpha D\xi_2)+\alpha \xi_2-a_2\xi_1-e_j,
\end{align*}
where $\alpha=\min\{1, \frac{a_2}{2((2n+1)\|D^2\xi_2\|+C_p \|D\xi_2\|+1)}\}$.
In $B_R(y)\backslash B_{r/2}(y)$, $\xi_2=0$, then
\begin{align*}
&\,F_\varepsilon(D^2u+\alpha D^2\xi_2)-h_j(x,Du+\alpha D\xi_2)-\alpha \xi_2+a_2\xi_1+e_j\\
=&\,F_\varepsilon(D^2u)-h_j(x,Du)+a_2\xi_1+e_j\geq 0.
\end{align*}
On $\partial B_R(y)$, we have $u+\alpha \xi_2=u=v$, this implies $v\geq u+\alpha \xi_2$ in $\overline{B}_R(y)$. By the fact of $\xi_2=1$ in $\overline{B}_{r/4}(y)$, we obtain
$$v\geq u+\alpha,\quad \text{in}\,\,\overline{B}_{r/4}(y).$$

$\mathbf{Step\,2:}$  Next we construct a barrier of the linearized operator to propagate this separation across the annulus $B_{R/2}(y)\backslash \overline{B}_{r/4}(y)$. Define the auxiliary function
$$\phi(x)=z\cdot Dv(x)-v(x)+v(y)+\frac{t_1}{2}|z|^2-\frac{t_2}{2}|Dv(x)-Dv(y)|^2,$$
where $z=x-y$ and $t_1,t_2$ are positive constants will be chosen later. Choose $t_1=\max\left\{\frac{128C_v}{R}\right\}$, $t_2=\min\left\{\frac{R^2}{256C_v^2}\right\}$, thus $\phi\geq \frac{7t_1R^2}{64}$ on $\partial B_{R/2}(y)$, $\phi\leq \frac{5t_1R^2}{128}$ in $B_{R/4}(y)$, $\phi\geq -\frac{t_1R^2}{64}$ in $\overline{B}_{R/2}(y)$. For convenience, set
$$L_v=F_\varepsilon^{ik}\partial_{ik}-(h_j)_{p_i}\partial_i,\quad F_\varepsilon^{ik}=\frac{\partial F_\varepsilon}{\partial v_{ik}},\quad (h_j)_{p_i}=\frac{\partial h_j}{\partial p_i}.$$
Through direct calculation
$$L_v(v_l)=F_\varepsilon^{ik}v_{ikl}-(h_j)_{p_i}v_{il}=(h_j)_l+v_l-u_l-a_2(\xi_1)_l,$$
and
\begin{equation}\label{eq120902}
\begin{aligned}
L_v\phi=&\,\sum_l z_lL_v(v_l)+\sum_{i,k}F_\varepsilon^{ik}v_{ik}+t_1\sum_i F_\varepsilon^{ii}-t_1(h_j)_{p_i}z_i\\
&\,-t_2\sum_l(v_l(x)-v_l(y))L_v(v_l)-t_2\sum_{i,k,l}F_\varepsilon^{ik}v_{li}v_{lk}\\
%=&\,\sum_l[z_l+t_2(v_l(x)-v_l(y))][(h_j)_l+v_l-u_l-a_2(\xi_1)_l]+F_\varepsilon\\
%&\,+t_1\sum_i F_\varepsilon^{ii}-t_1(h_j)_{p_i}z_i-t_2\sum_{i,k,l}F_\varepsilon^{ik}v_{li}v_{lk}\\
\leq&\, C't_1-t_2\sum_{i,k,l}F_\varepsilon^{ik}v_{li}v_{lk},
\end{aligned}
\end{equation}
where $C'\geq1$ depends on $n,r, R, C_v, \|u\|_{C^1}, \|f\|_{C^1}$.

$\mathbf{Step\,3:}$ Consider the exponential auxiliary function
$$\omega=\left[\exp\left(\frac{t_1R^2/16-\phi}{\beta}\right)-1\right]_+,$$
where $0<\beta\leq 1$, and we only focus on $\omega>0$ in the following proof. Thus $\omega\leq \exp\left(\frac{5t_1R^2}{64\beta}\right)-1=\omega_{max}$ in $B_{R/2}(y)$, $\omega\geq \exp\left(\frac{3t_1R^2}{128\beta}\right)-1=\omega_{min}$ in $B_{R/4}(y)$.
Let $\alpha_1=\frac{\alpha}{1+\omega_{max}}$, then on the interior boundary $\partial B_{r/4}(y)$
$$\alpha_1\omega\leq \alpha_1\omega_{max}=\frac{\omega_{max}}{1+\omega_{max}}\alpha\leq \alpha\leq v-u.$$
On the outer boundary $\partial B_{R/2}(y)$, $\omega=0$ implies $\alpha_1\omega\leq v-u$. Hence
$$v-u\geq \alpha_1\omega, \quad \text{on}\,\,\partial(B_{R/2}(y)\backslash B_{r/4}(y)).$$
A direct computation shows that
\begin{align}\label{eq121401}
(L_v-1)\omega=\beta^{-1}\exp\left(\frac{t_1R^2/16-\phi}{\beta}\right)\left[-L_v\phi+\beta^{-1}\sum_{i,k}F_\varepsilon^{ik}\phi_i\phi_k-\beta\right]+1.
\end{align}

Assume that $D^2v$ is diagonal at $x_0 \in B_{R/2}(y)\backslash B_{r/4}(y)$, $\mu=(\mu_{1},\mu_{2},\cdots,\mu_{n})$, $\kappa=(\kappa_{1},\kappa_{2},\cdots,\kappa_{n})$ are eigenvalue vectors of matrix $D^{2}v$ and $V_\varepsilon=(1+\varepsilon)\triangle vI-D^{2}v$, respectively. Denote $\mu_1\geq \cdots \geq \mu_n$, thus $\kappa_i=(1+\varepsilon)\sum_j\mu_j-\mu_i>0$ and
$$\sum_i \kappa_i=[n(1+\varepsilon)-1]\triangle v>0,\quad \mu_1\geq \frac{\triangle v}{n}>0.$$
By $\sum_i \kappa_i\geq (n-1)\kappa_2$, we have
$$\kappa_2\leq \frac{\sum_i \kappa_i}{n-1}\leq \frac{n(1+\varepsilon)-1}{n-1}\triangle v\leq 2\triangle v.$$
A direct calculation gives
$$\widetilde{F}_\varepsilon^{ii}=\frac{\partial F_\varepsilon}{\partial \kappa_i}=\frac{F_\varepsilon^2 }{\kappa_i^2},\quad F_\varepsilon^{ii}=\frac{\partial F_\varepsilon}{\partial \mu_i}=(1+\varepsilon)\sum_j \widetilde{F}_\varepsilon^{jj}-\widetilde{F}_\varepsilon^{ii},$$
%$$F_\varepsilon^{ii}=\frac{\partial F_\varepsilon}{\partial \mu_i}=(1+\varepsilon)\sum_j \widetilde{F}_\varepsilon^{jj}-\widetilde{F}_\varepsilon^{ii},$$
then for $i\geq 2$
$$F_\varepsilon^{ii}=F_\varepsilon^2\left[(1+\varepsilon)\sum_j \frac{1}{\kappa_j^2}-\frac{1}{\kappa_i^2}\right]\geq F_\varepsilon^2 \kappa_1^{-2}\geq\frac{1}{n^2}.$$
Moreover
$$F_\varepsilon^{11}\mu_1^2=\left[(1+\varepsilon)\sum_j \widetilde{F}_\varepsilon^{jj}-\widetilde{F}_\varepsilon^{11}\right]\mu_1^2
\geq\widetilde{F}_\varepsilon^{22}\mu_1^2
\geq\frac{F_\varepsilon^2 }{\kappa_2^2}\frac{(\triangle v)^2}{n^2}
\geq\frac{f_0^2}{64n^2}.$$
When $\sum_{i,k,l}F_\varepsilon^{ik}v_{li}v_{lk}\geq \frac{2C't_1}{t_2}$, we have
%$$-L_v\phi\geq -C't_1+t_2\sum_{i,k,l}F_\varepsilon^{ik}v_{li}v_{lk}\geq C't_1.$$
$$-L_v\phi+\beta^{-1}F_\varepsilon^{ik}\phi_i\phi_k-\beta\geq -L_v\phi-\beta\geq C't_1-\beta\geq \frac{1}{2},$$
by choosing $\beta\leq \frac{1}{2}$, $t_1\geq \frac{1}{C'}$.
When $\sum_{i,k,l}F_\varepsilon^{ik}v_{li}v_{lk}<\frac{2C't_1}{t_2}$. If $|z_1|\geq \frac{r}{8}$, we get
$$|z_1-t_2(v_1-v_1(y))|\geq |z_1|-|t_2(v_1-v_1(y))|\geq \frac{r}{16},$$
where $t_1=\max\{1, \frac{128C_v}{R}, \frac{512C'n^2R^2}{t_2r^2}\}$, $t_2=\min\{1, \frac{R^2}{256C_v^2}, \frac{r}{32C_v}\}$. Since $|z_1-t_2(v_1-v_1(y))|\leq16/r$, we get $z_1$ and $t_2(v_1-v_1(y))$ have the same sign. Hence, $|\phi_1|\geq \frac{r}{16}\mu_1$ and
$$\sum_{i,k}F_\varepsilon^{ik}\phi_i\phi_k\geq F_\varepsilon^{11}\phi_1^2\geq\frac{r^2}{256}F_\varepsilon^{11}\mu_1^2\geq \frac{r^2}{256}\times\frac{f_0^2}{64n^2}.$$
Next we prove the case $|z_1|< \frac{r}{8}$. In the domain $B_{R/2}(y)\backslash B_{r/4}(y)$, we have
\begin{align*}
\left(\sum_{i\geq 2}F_\varepsilon^{ii}t_1^2 z_i^2\right)^{\frac{1}{2}}\geq\left(\frac{t_1^2}{n^2}\sum_{i\geq 2} z_i^2\right)^{\frac{1}{2}}\geq \frac{t_1r}{8n}.
\end{align*}
Since $|z_i-t_2(v_i-v_i(y))|\leq R$, we get
\begin{align*}
\left[\sum_{i\geq 2}F_\varepsilon^{ii}v_{ii}^2(z_i-t_2(v_i-v_i(y)))^2\right]^{\frac{1}{2}}\leq R \left[\sum_{i}F_\varepsilon^{ii}v_{ii}^2\right]^{\frac{1}{2}}\leq R\sqrt{\frac{2C't_1}{t_2}}\leq \frac{t_1r}{16n},
\end{align*}
it follows that
\begin{align*}
\left(\sum_{i\geq 2}F_\varepsilon^{ii}\phi_i^2\right)^{\frac{1}{2}}%=&\,\left\{\sum_{i\geq 2}F_\varepsilon^{ii}\left[t_1z_i+v_{ii}(z_i-t_2(v_i-v_i(y)))\right]^2\right\}^{\frac{1}{2}}\\
\geq\left(\sum_{i\geq 2}F_\varepsilon^{ii}t_1^2z_i^2\right)^{\frac{1}{2}}-\left\{\sum_{i\geq 2}F_\varepsilon^{ii}v_{ii}^2\left[z_i-t_2(v_i-v_i(y))\right]^2\right\}^{\frac{1}{2}}
%\geq&\,\frac{t_1r}{8n}-\frac{t_1r}{16n}\\
\geq\frac{t_1r}{16n}.
\end{align*}
Set $C_r=\frac{r^2}{256n^2}\min\left\{\frac{f_0^2}{64},1\right\}$, then $\sum_{i,k}F_\varepsilon^{ik}\phi_i\phi_k\geq C_r$. Fix $\beta=\min\left\{\frac{1}{2},\frac{C_r}{C't_1+1}\right\}$
\begin{align*}
-L_v\phi+\beta^{-1}\sum_{i,k}F_\varepsilon^{ik}\phi_i\phi_k-\beta
\geq -C't_1+\frac{C_r}{\beta}-\beta
\geq \frac{1}{2}.
\end{align*}
Consequently, we obtain
$$(L_v-1)\omega\geq 0, \quad \text{in}\,\,\overline{B}_{R/2}(y)\backslash B_{r/4}(y).$$

Since $h(x,\cdot)$ is convex and $F_\varepsilon$ is concave, we have $(L_v-1)(v-u)\leq 0$. The comparison principle gives $v-u\geq \alpha_1 \omega$ in $\overline{B}_{R/2}(y)\backslash B_{r/4}(y)$.
Hence, $v-u\geq c_0$ in $B_{R/4}(y)$ by choosing $c_0=\min\{\alpha,\alpha_1\omega_{min}\}$, which is independent of $\varepsilon$ and $j$.
\end{proof}

Take a subsequence $v_{\varepsilon_l, j_l}$ with $\varepsilon_l\rightarrow 0$ and $j_l \rightarrow \infty$, Lemma \ref{le121301} yields $\|v_{\varepsilon_l, j_l}\|\leq M+C_0R^2$. By the Arzela-Ascoli's theorem, $v_{\varepsilon_l,j_l}$ uniformly converges $v$. For every symmetric matrix $H$, we have
\begin{align}
|F_\varepsilon(H)-F_0(H)|\leq \varepsilon|tr H|\leq n\varepsilon \|H\|_{op},
\end{align}
thus $F_{\varepsilon_l}$ converges to $F_0$ uniformly on bounded matrix sets. Meanwhile, $e_{j_l}\rightarrow 0$, $h_{j_l}\rightarrow h$ and the limit $v$ satisfies $F_0(D^2v)=h(x,Dv)+v-u-a_2\xi_1$ in $B_R(y)$.

%Suppose that $\phi\in C^2$ touches $v$ from above at $x_*\in B_R(y)$, thus
%$$\phi(x_*)=v(x_*), \quad \phi(x)=v(x), \quad \text{near}\, x_*.$$
%Let $\phi_\delta=\phi+\delta|x-x_*|^4$, the concavity of $F_{\varepsilon_j}$ yields
%\begin{align*}
%F(D^2\phi_\delta)\leq F(D^2u)+\sum_{ij}\phi_{ij}=f(x,u,Du)+\sum_{ij}\phi_{ij},
%\end{align*}

Suppose that $\phi\in C^2$ touches $v-u$ from above at $x_*\in B_R(y)$ such that $\phi(x_*)=v(x_*)-u(x_*)$, $\phi(x)\geq v(x)-u(x)$ near $x_*$, then $\phi+u$ touches $v$ from above and
\begin{align*}
F_0(D^2u+D^2\phi)\geq&\, h(x_*, Du+D\phi)+(v-u)(x_*)-a_2\xi_1(x_*)\\
\geq&\,f(x_*,u,Du)+\sum_if_{p_i}\phi_i+(v-u)(x_*)-a_2\xi_1(x_*).
\end{align*}
On the other hand, since $F_0$ is concave and coincides with $F$ in the neighborhood of $D^2u(x_*)$, we get
\begin{align*}
F_0(D^2u+D^2\phi)\leq F_0(D^2u)+\sum_{i,j}F^{ij}\phi_{ij}= f(x_*,u,Du)+\sum_{i,j}F^{ij}\phi_{ij},
\end{align*}
which yields $L\phi=\sum_{i,j}F^{ij}\phi_{ij}-\sum_if_{p_i}\phi_i\geq v-u-a_2\xi_1$.
In $B_{R}(y)\backslash \overline{B}_{r}(y)$, $\xi_1=0$, which implies
\begin{align}\label{eq121403}
L\phi\geq v-u,\quad \text{in}\,\, B_{R}(y)\backslash \overline{B}_{r}(y)
\end{align}
in the viscosity sense.

%%%%%%%%%%%%%%%%%%%%%%%%%%%%%%%%%%%%%%%%%%%%%%%%%%%%%%%%%%%%%%%%%%%%%%%%%%%%%%%%%%%%%%%%%%%%%%%%%%%%%%%%%%%%%%%%%%%%%%%%%%%%%%%%%%%%%%%%%%%%%%%%%%%%%%%%%%%%%%%%%%%%
\section{The doubling inequality}
\begin{theorem}
Let $u$ and $f$ be as in Theorem \ref{Thm120401}. Assume $0<r<\frac{R}{8}$, $0<R\leq \min\{\frac{1}{4}, \frac{n-1}{4n(C_p+1)}\}$, then the following inequality holds
\begin{equation}
\sup_{B_{R/4}(y)}\Delta u\leq C\left(1+\sup_{B_r(y)}\Delta u\right),
\end{equation}
where $C$ depends only on $n,r,R, f_0, M, \|f\|_{C^2}$.
\end{theorem}
\begin{proof}
Consider $\Phi(x)=\varphi(\triangle u)^{a_3}e^{\gamma g(x)}$, where
$$\varphi=\left(v-u-\frac{c_0}{2}\right)_+,\quad g(x)=\frac{1}{2}|Du(x)-Du(y)|^2,$$
thus $\varphi=0$ on $\partial B_R(y)$. Since $0\leq v-u\leq C_0(R^2-|x-y|^2)$ in $B_R(y)$ and $v-u\geq c_0$ in $B_{R/4}(y)$, we have $0\leq \varphi\leq C_0R^2$ in $B_{R/2}(y)$, $\varphi\geq \frac{c_0}{2}$ in $B_{R/4}(y)$.
Assume that $\Phi(x)$ attains its maximum at $x_0$. If $x_0\in \partial B_R(y)$, thus $\Phi(x_0)=0$. 

If $x_0\in \overline{B}_r(y)$, we have
$$\Phi(x_0)=\varphi(x_0)[\triangle u(x_0)]^{a_3}e^{\gamma g(x_0)}\leq C_0R^2\left(\sup_{B_r(y)}\triangle u\right)^{a_3}e^{2\gamma M^2}.$$
By $\Phi(x)\leq \Phi(x_0)$ for any $x\in B_{R/4}(y)$, we show $\sup_{B_{R/4}(y)}\triangle u\leq C\sup_{B_r(y)}\triangle u$.

If $x_0\in B_R(y)\backslash\overline{B}_r(y)$, we divide the proof into two cases:

$\mathbf{Case\,1:}$ $\sum_{i,k,l}F^{ik}u_{li}u_{lk}<\delta (\triangle u)^2$. Define $\varphi^*=\Phi_{max}(\triangle u)^{-a_3}e^{-\gamma g(x)}$, thus $\varphi^*(x)\geq \varphi(x)$ and $\varphi^*(x_0)=\varphi(x_0)>0$.  A direct calculation yields
\begin{align}
0=&\,(\log \varphi^*)_i+a_3(\log \triangle u)_i+\gamma g_i,\\
0=&\,L(\log \varphi^*)+a_3L(\log \triangle u)+\gamma Lg. \label{eq121404}
\end{align}
From the concavity of $F$
\begin{align*}
F(D^2u+D^2\varphi^*)\leq f(x_0,u,Du)+\sum_{i,j}F^{ij}\varphi^*_{ij}.
\end{align*}
Since $\varphi^*+c_0/2$ touches $v-u$ from above at $x_0$,
\eqref{eq121403} gives
\begin{align*}
\frac{L\varphi^*}{\varphi^*}(x_0)\geq \frac{(v-u)(x_0)}{\varphi(x_0)}= \frac{\varphi(x_0)+c_0/2}{\varphi(x_0)}\geq 1.
\end{align*}
%Since $u+\varphi^*+\frac{c_0}{2}\geq u+\varphi+\frac{c_0}{2}=v$, we have
%\begin{align*}
%F(D^2u+D^2\varphi^*)
%\geq&\, h(x_0, Du+D\varphi^*)+(v-u)(x_0)-a_2\xi_1(x_0)\\
%\geq&\,f(x_0,u,Du)+\sum_if_{p_i}\varphi^*_i+(v-u)(x_0)\\
%\geq&\,F(D^2u+D^2\varphi^*)-\sum_{i,j}F^{ij}\varphi^*_{ij}+\sum_if_{p_i}\varphi^*_i+(v-u)(x_0),
%\end{align*}
%whereby
%$$\frac{L\varphi^*}{\varphi^*}(x_0)\geq \frac{(v-u)(x_0)}{\varphi^*(x_0)}\geq \frac{\varphi(x_0)+c_0/2}{\varphi(x_0)}\geq 1.$$
The upper contact with $\varphi$ at $x_0$ gives $|D\varphi^*|\leq Lip\, \varphi\leq C_v+M$.
From Theorem \ref{thm121401}
\begin{equation}\label{eq121405}
\begin{aligned}
a_3L(\log \triangle u)%\geq&\, \frac{a_3}{4}\sum_{i,j}F^{ij}(\log \triangle u)_i(\log \triangle u)_j-C_Ja_3\\
%=&\,\frac{1}{4a_3}\sum_{i,j}F^{ij}\left[(\log \varphi^*)_i+\gamma g_i\right]\left[(\log \varphi^*)_j+\gamma g_j\right]-C_Ja_3\\
\geq&\,\frac{1}{8a_3}\sum_{i,j}F^{ij}(\log \varphi^*)_i(\log \varphi^*)_j-\frac{M^2\gamma^2}{a_3}\sum_{i,j,l}F^{ij}u_{li}u_{lj}-C_Ja_3.
\end{aligned}
\end{equation}
For other terms in \eqref{eq121404}
\begin{align}
Lg\geq&\, \sum_{i,j,l}F^{ij}u_{li}u_{lj}-C_l,\label{eq121406}\\
L(\log \varphi^*)\geq&\,1-\sum_{i,k}F^{ik}(\log \varphi^*)_i(\log \varphi^*)_k.\label{eq121407}
\end{align}
Substitute \eqref{eq121405}-\eqref{eq121407} into \eqref{eq121404}
\begin{align*}
0
\geq&\,1+\left(\frac{1}{8a_3}-1\right)\sum_{i,k}F^{ij}(\log \varphi^*)_i(\log \varphi^*)_j-C_Ja_3-C_l\gamma\\
&\,+\left(\gamma-\frac{M^2\gamma^2}{a_3}\right)\sum_{i,j,l}F^{ij}u_{li}u_{lj}\\
\geq&\, 1-C_Ja_3-C_l\gamma\\
\geq&\, \frac{3}{4},
\end{align*}
where we choose $\gamma=\frac{a_3}{16(1+M^2)}$ and $a_3=\min\left\{\frac{1}{16}, \frac{1}{4(1+C_J+C_l/16(1+M^2))}\right\}$. This implies a contradiction.

$\mathbf{Case\,2:}$ $\sum_{i,j,k}F^{ij}u_{ki}u_{kj}> \frac{1}{100n^2} (\triangle u)^2$. By Remark \ref{re121401} and \eqref{eq121406}, \eqref{eq121407}
\begin{align*}
0\geq&\,1-\sum_{i,j}F^{ij}(\log \varphi^*)_i(\log \varphi^*)_j+\gamma\sum_{i,j,l}F^{ij}u_{li}u_{lj}-C_l\gamma\\
&\,-a_3\sum_{i,j}F^{ij}(\log \triangle u)_i(\log \triangle u)_j-a_3C_J.
\end{align*}
Apply the Cauchy-Schwarz inequality
\begin{align*}
a_3\sum_{i,j}F^{ij}(\log \triangle u)_i(\log \triangle u)_j
%=&\,\frac{1}{a_3}\sum_{i,j}F^{ij}\left[(\log \varphi^*)_i+\gamma g_i\right]\left[(\log \varphi^*)_j+\gamma g_j\right]\\
%\leq&\,\frac{2}{a_3}\sum_{i,j}F^{ij}(\log \varphi^*)_i(\log \varphi^*)_j+\frac{2\gamma^2}{a_3}\sum_{i,j}F^{ij}g_ig_j\\
\leq&\,\frac{2}{a_3}\sum_{i,j}F^{ij}(\log \varphi^*)_i(\log \varphi^*)_j+\frac{8M^2\gamma^2}{a_3}\sum_{i,j,l}F^{ij}u_{li}u_{lj}.
\end{align*}
%thus
%\begin{align*}
%0\geq&\,1-\left(1+\frac{2}{a_3}\right)\sum_{i,k}F^{i,j}(\log \varphi^*)_i(\log \varphi^*)_j\\
%&\,+\left(\gamma-\frac{8M^2\gamma^2}{a_3}\right)\sum_{i,j,l}F^{ik}u_{li}u_{lj}-C_Ja_3-C_l\gamma.
%\end{align*}
By the fact of $\gamma-\frac{8M^2\gamma^2}{a_3}\geq \frac{\gamma}{2}$ and $1-C_Ja_3-C_l\gamma\geq \frac{3}{4}$
\begin{align*}
 \frac{3}{4}+\frac{\gamma}{2}\sum_{i,j,l}F^{ik}u_{li}u_{lj}
\leq\left(1+\frac{2}{a_3}\right)+\frac{(n-1)(C_v+M)^2}{\varphi^2}.
\end{align*}
Hence $\varphi(x_0)\triangle u(x_0)\leq C$. Since $\Phi(x)\leq \Phi(x_0)$, we obtain
$$\sup_{B_{R/4}(y)}\triangle u\leq C.$$
\end{proof}

%%%%%%%%%%%%%%%%%%%%%%%%%%%%%%%%%%%%%%%%%%%%%%%%%%%%%%%%%%%%%%%%%%%%%%%%%%%%%%%%%%%%%%%%%%%%%%%%%%%%%%%%%%%%%%%%%%%%%%%%%%%%%%%%%%%%%%%%%%%%%%%%%%%%%%%%%%%%%%%%%%%%
\section{The proof of Theorem \ref{Thm120401}}
If the Hessian estimate is false, there exists sequences $\{u_j\}$ and $\{f_j\}$ that satisfy
$$\|u_j\|_{C^1}\leq M, \quad \|f_j\|_{C^2}\leq L,\quad f_j\geq f_0>0,\quad D_{pp}f_j\geq 0,$$
but $|D^2 u_j (0)| \rightarrow \infty$ as $j \rightarrow \infty$. According to Arzela-Ascoli's theorem, up to a subsequence, $u_j$ uniformly converges to  $u$, and $f_j$  uniformly converges to $f$. Since $U_j>0$, each $u_j$ satisfies $F_0(D^2u_j)=f_j(x,u_j,Du_j)$. By the stability of viscosity solutions under locally uniform convergence (see Section 6 of \cite{CIL92}), the limit function $u$ is a viscosity solution of $F_0(D^2u)=f(x,u,Du)$.

\begin{lemma}\label{le121001}
Let $u_j\in C^4(B_2)$ be admissible solutions of equation
$$F(D^2u_j)=\widetilde{F}(U_j)=\frac{\sigma_n}{\sigma_{n-1}}(U_j)=f_j(x_j,u_j,Du_j).$$
For any $B_\rho(x_0)\subset B_2$, $0<\rho\leq 1$, the affine function $l(x)$ with $|Dl|\leq M$ satisfies
\begin{align}
\sup_{B_{\rho/2(x_0)}}|D(u_j-l)|\leq C\left(\rho^{-1}\sup_{B_{\rho(x_0)}}|u_j-l|+\rho\right).
\end{align}
Furthermore
\begin{align}\label{eq122101}
Lip_{B_{\rho/2(x_0)}}|u-l|\leq C\left(\rho^{-1}\sup_{B_{\rho(x_0)}}|u-l|+\rho\right).
\end{align}
\end{lemma}
\begin{proof}
Fix $j$ and write $\widehat{u}=u_j$, $g=f_j$. Set
$$T=\sup_{B_{\rho(x_0)}}|\widehat{u}-l|+\rho^2,\quad \psi(X)=\frac{(\widehat{u}-l)(x_0+\rho X)}{T}, \quad X\in B_1$$
thus $x=x_0+\rho X\in B_\rho(x_0)$, $|\psi|\leq 1$ and $T\geq \rho^2$. A direct calculation yields
\begin{align*}
L_\rho \psi=\frac{\rho^2}{T}\left(g-g_{p_i}(\widehat{u}-l)_i\right),\quad L_\rho \psi_k=\frac{\rho^3}{T}(g_k+g_z\widehat{u}_k),
\end{align*}
where $L_\rho=F^{ik}\partial_{X_iX_k}-\rho g_{p_i}\partial_{X_i}$. Consider the auxiliary function $\Psi=\theta|D\psi|e^\varsigma$, where $\theta(X)=1-|X|^2$, $\varsigma=-\frac{1}{8}\log(2-\psi)$. Assume that $\Psi$ attains its maximum at $X_0$ and $D^2\widehat{u}(X_0)$ is diagonal. Without loss of generality, we suppose that $\theta|D\psi|\geq 96$.
 At $X_0$, we have
\begin{align}
0=&\,(\log \theta)_i+(\log |D\psi|)_i+\varsigma'\psi_i, \label{eq121202}\\
0\geq&\, L_\rho(\log \theta+\log |D\psi|+\varsigma)\label{eq121408}.
\end{align}
A simple calculation verification shows that
\begin{equation}\label{eq121409}
\begin{aligned}
L_\rho(\log|D\psi|)=&\,\frac{L_\rho(|D\psi|^2)}{2|D\psi|^2}-\frac{1}{2|D\psi|^4}\sum_{i,k}F^{ik}(|D\psi|^2)_i(|D\psi|^2)_k\\
\geq&\,\frac{\sum\limits_{i,k,l}F^{ik}\psi_{li}\psi_{lk}}{|D\psi|^2}+\frac{\sum_l\psi_lL_\rho \psi_l}{|D\psi|^2}-2\sum_{i,k}F^{ik}(\log |D\psi|)_i(\log |D\psi|)_k\\
\geq&\,\frac{\sum\limits_{i,k,l}F^{ik}\psi_{li}\psi_{lk}}{|D\psi|^2}-C-2\sum_{i,k}F^{ik}(\log |D\psi|)_i(\log |D\psi|)_k,
\end{aligned}
\end{equation}
and
\begin{align}
&L_\rho(\log \theta)=\frac{L_\rho \theta}{\theta}-\frac{\sum_{i,k}F^{ik}\theta_i\theta_k}{\theta^2}\geq -\frac{C}{\theta^2},\label{eq121410}\\
&L_\rho\varsigma=\varsigma'L_\rho \psi+\varsigma''\sum_{i,k}F^{ik}\psi_{i}\psi_{k}\geq -C+\varsigma''\sum_{i,k}F^{ik}\psi_{i}\psi_{k}.\label{eq121411}
\end{align}
Combine \eqref{eq121408}-\eqref{eq121411}
\begin{align*}
0\geq&\,\frac{\sum_{i,k,l}F^{ik}\psi_{li}\psi_{lk}}{|D\psi|^2}-2\sum_{i,k}F^{ik}(\log |D\psi|)_i(\log |D\psi|)_k\\
&\,+\varsigma''\sum_{i,k}F^{ik}\psi_{i}\psi_{k}-\frac{2}{\theta^2}.
\end{align*}
By the Cauchy inequality and \eqref{eq121202}
\begin{equation}\label{eq121203}
\begin{aligned}
0\geq&\,\frac{\sum_{i,k,l}F^{ik}\psi_{li}\psi_{lk}}{|D\psi|^2}+[\varsigma''-4(\varsigma')^2]\sum_{i,k}F^{ik}\psi_{i}\psi_{k}-\frac{2}{\theta^2}\\
\geq&\, \frac{\sum_{i,k,l}F^{ik}\psi_{li}\psi_{lk}}{|D\psi|^2}-\frac{2}{\theta^2},
\end{aligned}
\end{equation}
where $\varsigma''-4(\varsigma')^2\geq 0$. Denote $e=\frac{D\psi}{|D\psi|}$, thus
$$e^TD^2\psi e=-|D\psi|e\cdot D(\log \theta)-\varsigma'|D\psi|^2\leq \frac{2|D\psi|}{\theta}-\frac{|D\psi|^2}{24}\leq -\frac{|D\psi|^2}{48},$$
which implies $\sum_{\psi_{ii}<0}\psi_{ii}e_i^2\leq\sum_{i}\psi_{ii}e_i^2\leq -\frac{|D\psi|^2}{48}$.
%\begin{align*}
%\sum_i|\psi_{ii}|e_i^2=&\,\sum_{\psi_{ii}<0}|\psi_{ii}|e_i^2+\sum_{\psi_{ii}\geq0}|\psi_{ii}|e_i^2\\
%=&\,-\sum_{\psi_{ii}<0}\psi_{ii}e_i^2+\sum_{\psi_{ii}\geq0}\psi_{ii}e_i^2\\
%\geq&\, -\frac{|D\psi|^2}{48}.
%\end{align*}
Since
$$\frac{|D\psi|^2}{48}\leq \left(\sum_{\psi_{ii}<0}|\psi_{ii}|e_i^2\right)^2\leq \left(\sum_{\psi_{ii}<0}\psi_{ii}^2\right)\left(\sum_{\psi_{ii}<0}e_i^4\right)\leq \sum_{\psi_{ii}<0}\psi_{ii}^2,$$
we have $\sum_{\psi_{ii}<0}\psi_{ii}^2\geq \frac{|D\psi|^4}{48^2}$, it follows that
\begin{align}\label{eq121204}
\sum_{i,k,l}F^{ik}\psi_{li}\psi_{lk}=\sum_iF^{ii}\psi_{ii}^2\geq \sum_{\psi_{ii}<0}F^{ii}\psi_{ii}^2\geq \frac{1}{n^2}\sum_{\psi_{ii}<0}\psi_{ii}^2\geq \frac{|D\psi|^4}{48^2n^2}.
\end{align}
Conbine \eqref{eq121203} and \eqref{eq121204}, $\theta |D\psi|\leq C$. When $X\in B_{1/2}$, $x\in B_{\rho/2(x_0)}$, we derive that
$$\sup_{B_{\rho/2(x_0)}}|D(u_j-l)|\leq C\left(\rho^{-1}\sup_{B_{\rho(x_0)}}|u_j-l|+\rho\right).$$
For $x,x'\in B_{\rho/2(x_0)}$
$$|(u_j-l)(x)-(u_j-l)(x')|\leq C\left(\rho^{-1}\sup_{B_{\rho(x_0)}}|u_j-l|+\rho\right)|x-x'|,$$
then we obtain \eqref{eq122101} by letting $j\rightarrow \infty$, $u_j\rightarrow u$.

\end{proof}

\begin{lemma} (Second-order Peano expansion) \label{le121701}
Let $u$ be the locally uniform limit of $u_j$ in Lemma \ref{le121001}. For almost every $y\in B_1$, there is a symmetric matric $A_y$ such that
$$u(x)=u(y)+Du(y)\cdot (x-y)+\frac{1}{2}(x-y)^TA_y(x-y)+o(|x-y|^2)\quad \text{as}\,\, x\rightarrow y.$$
\end{lemma}
\begin{proof}
Choose a non-negative function $\zeta\in C^\infty_0(B_2)$ such that $0\leq \zeta\leq 1$, $\zeta=1$ in $\overline{B}_{3/2}$ and supp $\zeta\Subset B_{7/4}$, thus
\begin{align*}
\int_{B_{3/2}}\zeta |D^2u_j|\leq C_n\int_{B_2}\zeta \triangle u_j=-C_n\int_{B_2}D\zeta \cdot D u_j\leq CM,
\end{align*}
where $|D^2u_j|\leq C_n\triangle u_j$ and $|Du_j|\leq M$. Then
$$||Du_j||_{BV}\leq \int_{B_{3/2}} |Du_j|dx+\int_{B_{3/2}} |D^2u_j| dx\leq C.$$
By $BV$ compactness theorem  \cite{EG92} for $BV$ functions and $u_j\rightarrow u$, we have $Du_j\rightarrow Du\in BV_{loc}$, then the distributional Hessian $D^2u$ is a matrix valued Radon measure. By the Lebesgue decomposition theorem  \cite{EG92}, we may write $D^2u= Adx+ \mu^s$, $\mu^s \bot dx$, where $dx$ denotes the $n$-dimensional Lebesgue measure, $A\in L^1_{loc}$ denotes the absolutely continuous part with respect to $dx$, and $\mu^s$ denotes the singular part. By the uniqueness of the Lebesgue decomposition, \(A_{ij}=A_{ji}\) almost everywhere. Hence \(A\) is symmetric almost everywhere.

Choose a point $y\in B_1$ where $u$ is differentiable, $A(y)$ is symmetric. By applying Rademacher's theorem, the Lebesgue differentiation theorem and the differentiation theorem for measures (see \cite{EG92}), we have
\begin{equation}\label{eq121003}
    \lim_{\rho\rightarrow 0}\fint_{B_\rho(y)}|Du(x)-Du(y)|\,\mathrm{d}y=0,
\end{equation}
\begin{align}
\lim_{\rho\rightarrow 0}\fint_{B_\rho(y)}|A(x)-A(y)|dx=0,\label{eq121001}\\
\lim_{\rho\rightarrow 0}\frac{|D^2_su|(B_\rho(y))}{|B_\rho(y)|}=0.\label{eq121002}
\end{align}
%\begin{equation}\label{eq121003}
   % \lim_{\rho\rightarrow 0}\fint_{B_\rho(y)}|Du(x)-Du(y)|\,\mathrm{d}y=0.
%\end{equation}
%Fix any $y$ such that \eqref{eq121001} and \eqref{eq121002} hold, we next prove
%$$|u(x)-Q(x)|=o(|x-y|^2),$$
%where
Define $p_y=Du(y)$, $A_y=A(y)$ and
$$Q(x)=u(y)+p(y)\cdot (x-y)+\frac{1}{2}(x-y)^TA_y(x-y),$$
$$l(x)=u(y)+p(y)\cdot (x-y).$$
Set $m(\rho)=\fint_{B_\rho(y)}(Du-DQ)\,dx$, by symmetry of $B_\rho(y)$ and \eqref{eq121003}
\[
m(\rho)=\fint_{B_\rho(y)}Du(x)\,dx-Du(y)\to0, \quad\text{as }\rho\to0.
\]
Since $D^2(u-Q)=(A-A_y)\,dx+\mu^s$, it follows from
\eqref{eq121001} and \eqref{eq121002} that
\begin{align*}
\frac{|D^2(u-Q)|(B_\rho(y))}{|B_\rho(y)|}\leq \fint_{B_\rho(y)}|A(x)-A_y|\,dx+\frac{|\mu^s|(B_\rho(y))}{|B_\rho(y)|}=o(1).
\end{align*}
Applying the BV Poincar\'e inequality, we obtain
\[
\fint_{B_\rho(y)}|Du-DQ-m(\rho)|\,dx
\leq C_n\rho
\frac{|D^2(u-Q)|(B_\rho(y))}{|B_\rho(y)|}
=o(\rho).
\]
Hence, for any $\epsilon>0$ and all sufficiently small $\rho>0$
\[
|m(\rho/2)-m(\rho)|\leq 2^n\fint_{B_\rho(y)}|Du-DQ-m(\rho)|\,dx \leq\epsilon\rho.
\]
Since $m(2^{-j}\rho)\to0$ as $j\to\infty$, we have
\begin{align*}
|m(\rho)|\leq\sum_{j=0}^\infty
|m(2^{-j}\rho)-m(2^{-j-1}\rho)|\leq\epsilon\rho\sum_{j=0}^\infty 2^{-j}
=2\epsilon\rho.
\end{align*}
Hence, $\fint_{B_\rho(y)}|Du-DQ|\,dx=o(\rho)$. Similarly, by applying the Poincar\'e inequality
\begin{equation}\label{eq121201}
\fint_{B_\rho(y)}|u-Q|\,dx=o(\rho^2).
\end{equation}
%By applying the BV Poincar\'{e} inequality, we conclude that
%\begin{align}
%\fint_{B_\rho(y)}|Du-DQ|dx=o(\rho), \quad \text{as} \,\, \rho\rightarrow 0,\\
%\fint_{B_\rho(y)}|u-Q|dx=o(\rho^2), \quad \text{as} \,\, \rho\rightarrow 0. \label{eq121201}
%\end{align}
%From Lemma \ref{le121001}
%\begin{align}\label{eq121004}
%Lip_{B_{\rho/2(x_0)}}(u-l)\leq C\left(\rho^{-1}\sup_{B_\rho(x_0)}|u-l|+\rho\right).
%\end{align}
Note that
\begin{align}\label{eq121005}
\fint_{B_\rho(y)}|h(x)|dx\leq \fint_{B_\rho(y)}|u(x)-Q(x)|dx+\fint_{B_\rho(y)}|Q(x)-l(x)|dx\leq C_y\rho^2,
\end{align}
where $h(x)=u(x)-l(x)$. Let $\widetilde{\psi}(x)=d^n|h(x)|$, $d=dist(x, \partial B_\rho(y))=\rho-|x-y|$.
Assume that the positive maximum of $\widetilde{\psi}$ achieves at $x_1$, thus $d_1=\rho-|x_1-y|>0$. %For any $x\in B_{d_1/2}(x_1)$
%$$d=\rho-|x-y|\geq \rho-|x_1-y|-|x-x_1|\geq \frac{d_1}{2}.$$
By $\psi(x)\leq \psi(x_1)$
%If $\psi_(x_1)=0$, we have $|h(x)|\equiv 0$.
%$$\left(\frac{d_1}{2}\right)^n|h(x_1)|\leq d^n(x) |h(x)|\leq d_1^n |h(x_1)|,$$
%$$\left(\frac{d_1}{2}\right)^n|h(x)|\leq \psi(x)\leq \psi(x_1),$$
$$\sup_{B_{d_1/2}(x_1)}|h(x)|\leq 2^n |h(x_1)|.$$
When $|h(x_1)|<(d_1)^2$, we have $(d_1)^n|h(x_1)|\leq (d_1)^{n+2}\leq\rho^{n+2}$. When $|h(x_1)|\geq (d_1)^2$, by applying \eqref{eq122101} we get
\begin{align*}
Lip_{B_{d_1/4(x_1)}}h\leq&\, C\left[\left(\frac{d_1}{2}\right)^{-1}\sup_{B_{d_1/2}(x_1)}|h|+\frac{d_1}{2}\right]\\
\leq&\, C\left(2^{n+1}d_1^{-1}|h(x_1)|+\frac{d_1}{2}\right)\\
\leq&\, \frac{C^*}{d_1}|h(x_1)|.
\end{align*}
For $x\in B_{\theta d_1}(x_1)$, $\theta=\min\{\frac{1}{4}, \frac{1}{2(1+C^*)}\} $
\begin{align*}
|h(x)-h(x_1)|\leq \frac{C^*}{d_1}|h(x_1)||x-x_1|\leq \frac{1}{2}|h(x_1)|,
\end{align*}
then
$$\int_{B_\rho(y)}|h(x)|\geq \int_{B_{\theta d_1}(x_1)}|h(x)|\geq \frac{1}{2}|h(x_1)||B_{\theta d_1}|.$$
Therefore, we obtain
$$(d_1)^n|h(x_1)|\leq C \int_{B_\rho(y)}|h(x)|+\rho^{n+2}.$$
By the fact of $d\geq \frac{1}{2}\rho$ for $x\in B_{\rho/2}(y)$
$$\left(\frac{\rho}{2}\right)^n|h(x)|\leq d^n|h(x)|\leq (d_1)^n|h(x_1)|\leq C \int_{B_\rho(y)}|h(x)|+\rho^{n+2}.$$
Recall \eqref{eq121005} and \eqref{eq122101}
%$$\sup_{B_{\rho/2}(y)}|u(x)-l(x)|\leq C_y\rho^2.$$
%Accord to \eqref{eq122101} %and $Lip_{B_{\rho/4}(y)}(Q-l)\leq \frac{\rho}{4}\|A(y)\|$
$$Lip_{B_{\rho/4}(y)}(u-l)\leq C_y\rho.$$
For a fixed $0<\epsilon\leq 1$, there exists $x'\in B_{\rho/8}(y)$ satisfying $|u(x')-Q(x')|> \epsilon \rho^2$. Choose $c_y=\min\{\frac{1}{8}, \frac{1}{2C_y}\}$ s.t. $B_{c_y \epsilon \rho}(x')\subset B_{\rho/4}(y)$, thus
$$|(u-Q)(x)-(u-Q)(x')|\leq C_y\rho|x-x'|\leq \epsilon C_yc_y\rho^2\leq \frac{\epsilon}{2}\rho^2,$$
which implies $|u(x)-Q(x)|\geq \frac{\epsilon}{2}\rho^2$ and
$$\int_{B_{\rho}(y)}|u(x)-Q(x)|dx\geq \int_{B_{c_y \epsilon \rho}(x')}|u(x)-Q(x)|dx\geq  \frac{\epsilon}{2}\rho^2|B_{c_y \epsilon \rho}|,$$
whereby
$$\fint_{B_{\rho}(y)}|u(x)-Q(x)|dx\geq  \frac{(c_y)^n}{2}\epsilon^{n+1} \rho^2.$$
This is in contradiction with $o(\rho^2)$ when $\rho$ is sufficiently small.  Consequently, we obtain $|u(x)-Q(x)|=o(\rho^2)$ in $B_{\rho/2}(y)$, which is precisely the required second order Peano differentiability at $y$.
\end{proof}

The remainder of proof is similar to the argument in \cite{Fan25} and \cite{SY25}. For the sake of completeness, we provide a brief sketch here. Fix a point $y\in B_{R/8}(0)$, there exists the quadratic polynomial $Q(x)$ such that $|u(x)-Q(x)|=o(|x-y|^2)$. For any $\epsilon>0$, test functions $Q_\epsilon^\pm=Q\pm\epsilon|x-y|^2$ contact $u$ from above and from below, respectively, on a sufficiently small neighborhood. Then
$$F_0(D^2Q_\epsilon^+)\geq f(y,u(y),p_y),\quad F_0(D^2Q_\epsilon^-)\leq f(y,u(y),p_y).$$
Letting $\epsilon\rightarrow 0$, we have $F_0(D^2Q)=f(y,u(y),p_y)\geq f_0$, which follows $tr(D^2Q)I-D^2Q>f_0I$. Then
$$F(D^2Q)=F_0(D^2Q)=f(y,Q(y),DQ(y))\geq f_0.$$
%Therefore, we conclude that $y$ is a twice differentiable point and $Q(x)$ is the quadratic polynomial such that
%$|u(x)-Q(x)|=o(|x-y|^2)$ near $y$. Moreover, we have $F(D^2Q)=f(y,Q(y),DQ(y))$.
Denote $v_j = u_j - Q$ near $y$, and consider the rescaled function $\bar{v}_j (\bar{x}) = \frac{1}{\rho^2} v_j (\rho \bar{x} + y)$ for small $\rho > 0$, $\bar{x} \in B_1 (0)$. Then
$$\|\bar{v}_j\|_{L^\infty (B_1)} \leq \rho^{-2}\|u_j (\rho \bar{x} + y) - u (\rho \bar{x} + y)\|_{L^\infty (B_1(0))} + o(1).$$
Moreover, $\bar{v}_j$ satisfies the equation
\begin{align*}
F(D^2 \bar{v}_j (\bar{x}) + D^2 Q )%=&\,F(D^2 u_j(\rho \bar{x} + y))\\
%=&\,f_j(\rho \bar{x} + y, u_j(\rho \bar{x} + y), Du_j(\rho \bar{x} + y))\\
=&\,f_j(\rho \bar{x} + y, \rho^2\bar{v}_j(x)+Q(\rho \bar{x} + y), \rho D\bar{v}_j(x)+DQ(\rho \bar{x} + y))\\
=&\,\bar{f}_j(x,\bar{v}_j, D\bar{v}_j).
\end{align*}
%Here and below, we retain the notation $F$ for a smooth degenerate elliptic modification of $F_0$ which agrees with $F_0$ on $\{F_0\geq f_0/2\}$.
Define
$$G(M,p,z,\bar{x})=F(M+D^2Q)-F(D^2Q)-\bar{f}_j(\overline{x},z,p)+\bar{f}_j(\overline{x},0,0)$$
for $(M,p,z,\bar{x}) \in \mathbb{S}^{n\times n}\times \mathbb{R}^n\times \mathbb{R} \times B_1$. It's easy to check that
\begin{align*}
G(D^2 \bar{v}_j,D \bar{v}_j,\bar{v}_j, \bar{x})
=&\,\bar{f}_j(\bar{x},0,0)-F(D^2Q)\\
=&\,f_j(\rho \bar{x} + y, Q(\rho \bar{x} + y), DQ(\rho \bar{x} + y))-f(y, Q(y),DQ(y)).
\end{align*}
Since $\operatorname{tr}(D^2Q)I-D^2Q>0$, $G$ is uniformly elliptic and continuously differentiable in a neighborhood of the origin. Moreover, $G$ is Lipschitz continuous in $p$ and $z$, and satisfies $G(0,0,0,\bar{x})=0$.
By $D^2Q\equiv D^2u(y)$ and $Q(y)=u(y)$, one can check that $G$ and $\bar{v}_j$ satisfy conditions of Theorem 5.1 in \cite{Fan25} which is a generalization of Savin's small perturbation theorem by choosing $\rho$ sufficiently small.
%Since $DF(D^2Q)$ is positive definite, $F$ is uniformly
%elliptic in a fixed neighborhood of $D^2Q$.
%We have $G(0,0,0,\bar{x})=0$ and, for $(M,p,z)$ in
%a fixed neighborhood of the origin,
%\[
%D_MG=DF(M+D^2Q),\qquad
%|D_pG|\leq L\rho,\qquad |D_zG|\leq L\rho^2.
%\]
%Thus (H1)--(H4) of Theorem~5.1 in \cite{Fan25} hold
%with the same constants and modulus of continuity for
%$D_MG$ for all $j$ and all sufficiently small $\rho$.
%Fix $0<\alpha<1$. The chain rule gives, uniformly in
%this neighborhood,
%\begin{align*}
%[G(M,p,z,\cdot)]_{C^{0,\alpha}(B_1)}
%&\leq C\rho,\\
%\|\bar{f}_j(\cdot,0,0)-F(D^2Q)\|_{C^{0,\alpha}(B_1)}
%&\leq C\rho+|(f_j-f)(y,Q(y),DQ(y))|,
%\end{align*}
%where $C$ is independent of $j$ and $\rho$.
%By the estimate for $\|\bar{v}_j\|_{L^\infty(B_1)}$ above and the convergence of $u_j$ and $f_j$, all three smallness conditions hold if we first fix $\rho$ sufficiently small and then take $j$ sufficiently large.
%Theorem~5.1 in \cite{Fan25} therefore gives
%\[
%\|\bar{v}_j\|_{C^{2,\alpha}(B_{1/2}(0))}\leq C.
%\]
%Since $D^2u_j(\rho\bar{x}+y)
%=D^2Q+D^2\bar{v}_j(\bar{x})$, we obtain
%\[
%\Delta u_j\leq C\quad\text{in }B_{\rho/2}(y)
%\]
%uniformly for all sufficiently large $j$.
It follows that $\|\bar{v}_j\|_{C^{2,\alpha} (B_{1/2}(0))} \leq C$ independent of $j$. Since $D^2u_j(\rho\bar{x}+y)=D^2Q+D^2\bar{v}_j(\bar{x})$, we obtain
$$\Delta u_j \leq C \mbox{ in } B_{\rho/2} (y) \mbox{ uniformly in } j.$$
For $0<r<\min\{\frac{\rho}{2},\frac{R}{8}\}$, the doubling inequality yields
\begin{align*}
|D^2 u_j (0)|\leq C(n) \triangle u_j(0)\leq C\left(1+\sup_{B_{r}(y)}\triangle u_j\right)\leq C,
\end{align*}
where $0\in B_{R/4}(y)$.
%Finally, we apply the doubling inequality finitely many times to propagate the uniform bound for $\triangle u_j$ to the origin.
This contradicts the assumption $|D^2 u_j (0)| \rightarrow \infty$.

\section{Counterexample}
\begin{proof}[Proof of Remark \ref{re121501}]
Let $n\geq 2$ and $0<\varepsilon\leq 1$. Following the proof of Fung \cite{Fung26}, we take 
$$w_\varepsilon(y)=\varphi_\varepsilon(y_1) +\frac{1}{2(1+\varepsilon)}\sum_{i=2}^n y_i^2,$$
where $\varphi_\varepsilon(0)=\varphi_\varepsilon'(0)=0$ and
\begin{equation}\label{eq121501}
 \frac{1}{\varphi_\varepsilon''(t)}+(n-2)(1+\varepsilon)=(n-1)^2\left[\frac{\varepsilon}{1+\varepsilon}+\frac{t^2}{2+t^2}\right]^{-1},
\end{equation}
by the fact of $4(n-2)\le(n-1)^2$
$$\frac{1}{\varphi_\varepsilon''(t)}
 \ge \frac23(n-1)^2-2(n-2)\ge\frac{(n-1)^2}{6}.$$
For $|t|\geq 1$, we also have
\[0<\frac{1}{\varphi_\varepsilon''(t)}\leq\frac{(n-1)^2(2+t^2)}{t^2}\leq 3(n-1)^2,\]
which implies that $\varphi_\varepsilon''(t)\geq 1/[3(n-1)^2]$. Then
\[
|\varphi_\varepsilon'(t)|
=\int_0^{|t|}\varphi_\varepsilon''(s)\,ds
\geq\int_1^{|t|}\varphi_\varepsilon''(s)\,ds
\geq\frac{|t|-1}{3(n-1)^2}.
\]
It follows that $\lim_{t\to\pm\infty}\varphi_\varepsilon'(t)=\pm\infty$. Since $\varphi_\varepsilon''>0$,  $\varphi_\varepsilon': \mathbb R\rightarrow \mathbb R$ is a diffeomorphism, then $Dw_\varepsilon(y)=\left(\varphi_\varepsilon'(y_1),\frac{y_2}{1+\varepsilon},\ldots,\frac{y_n}{1+\varepsilon}\right)$ is a diffeomorphism of $\mathbb R^n$ onto itself. Let $u_\varepsilon$ be the Legendre transform of $w_\varepsilon$, thus we have $x = Dw_\varepsilon(y)$, $u_\varepsilon(x) = \sum_{i=1}^{n} x_i y_i-w_\varepsilon(y)$, $y = Du_\varepsilon(x)$, $D^2u_\varepsilon(x) = \left(D^2w_\varepsilon(y)\right)^{-1}$.
In particular
$$D^2u_\varepsilon(x)=\operatorname{diag}\left(\frac{1}{\varphi_\varepsilon''(y_1)},
                  1+\varepsilon,\ldots,1+\varepsilon\right)\geq \frac{1}{6}I,$$
%Since
%$$\Delta u_\varepsilon=\frac{1}{\varphi_\varepsilon''(y_1)}+(n-1)(1+\varepsilon),$$
then the matrix $U_\varepsilon=\Delta u_\varepsilon I-D^2u_\varepsilon>0$ is diagonal and
%$$
%U_{\varepsilon,11}=(n-1)(1+\varepsilon),\quad
%U_{\varepsilon,ii}=\frac{1}{\varphi_\varepsilon''(y_1)}
%+(n-2)(1+\varepsilon),\quad i\geq 2,
%$$
\begin{align*}
\operatorname{tr}(U_\varepsilon^{-1})=\frac{1}{(n-1)(1+\varepsilon)}+\frac{n-1}{1/\varphi_\varepsilon''(y_1)+(n-2)(1+\varepsilon)}.
\end{align*}
By \eqref{eq121501}
\begin{align*}
 \frac{\sigma_{n-1}}{\sigma_n}(U_\varepsilon)
 &=\frac{1}{(n-1)(1+\varepsilon)}
   +\frac{n-1}{1/\varphi_\varepsilon''(y_1)+(n-2)(1+\varepsilon)}\\
 %&=\frac{1}{n-1}\left(\frac{1}{1+\varepsilon}
   %+\frac{\varepsilon}{1+\varepsilon}+\frac{y_1^2}{2+y_1^2}\right)\\
 &=\frac{1}{n-1}\left(1+\frac{y_1^2}{2+y_1^2}\right),
\end{align*}
which yields that
\begin{equation}\label{eq121502}
 \frac{\sigma_{n}}{\sigma_{n-1}}(U_\varepsilon)=f(p)=(n-1)\frac{2+p_1^2}{2(1+p_1^2)}, \quad Du_\varepsilon=p=(p_1,\cdots,p_n).
\end{equation}
According to $x_1=\varphi_\varepsilon'(y_1)$, we have
\[
|x_1|=|\varphi_\varepsilon'(y_1)|
\geq\frac{|y_1|-1}{3(n-1)^2}, \quad |y_1|\geq1.
\]
It follows that $|y_1|\leq1+3(n-1)^2|x_1|$, and it clearly holds for $|y_1|<1$. From $y=Du_\varepsilon(x)$, $y_i=(1+\varepsilon)x_i,\,i\geq 2$, we obtain $|Du_\varepsilon|\leq 6(n-1)^2+5$.
Then $u_\varepsilon(0)=0$ gives $\|u_\varepsilon\|_{C^1}\leq C(n)$. For (2), by \eqref{eq121502} we have $\frac{n-1}{2}\leq f\leq n-1$.
A direct computation gives
\[
f_{p_1}=-\frac{(n-1)p_1}{(1+p_1^2)^2},
\quad
f_{p_1p_1}=\frac{(n-1)(3p_1^2-1)}{(1+p_1^2)^3},
\]
while all other first and second order partial
derivatives vanish. Hence $\|f\|_{C^2}\leq C(n)$. Note that $f_{p_1p_1}(0)=-(n-1)<0$.
Finally, $Dw_\varepsilon(0)=0$, then
\[
 (u_\varepsilon)_{11}(0)=\frac{1}{\varphi_\varepsilon''(0)}
 =(1+\varepsilon)\left((n-1)^2\varepsilon^{-1}-(n-2)\right)
 \longrightarrow\infty ,
\]
which proves (3).
\end{proof}

\vskip 0.3cm
%{\bf Data Availability Statement}\quad This paper doesn't incorporate any data.
%\vskip 0.1cm
%{\bf Conflict of Interest}\quad The authors declare no conflict of interest.
%\vskip 0.1cm
{\bf AI disclosure:} The authors used ChatGPT to assist in preparing this manuscript. All AI assisted content was carefully revised by the authors. The authors take full responsibility for the entire manuscript.

%%%%%%%%%%%%%%%%%%%%%%%%%%%%%%%%%%%%%%%%%%%%%%%%%%%%%%%%%%%%%%%%%%%%%%%%%%%%%%%%%%%%%%%%%%%%%%%%%%%%%%%%%%%%%%%%%%%%%%%%%%%%%%%%%%%%%%%%%%%%%%%%%%%%%%%%%%%%%%%%%%%%

\end{document}